\documentclass[12pt]{article}

\usepackage{amsthm, amsfonts, amsmath, amssymb, bm}

\numberwithin{equation}{section}

\newtheorem{theorem}{Theorem}[section]
\newtheorem{lemma}[theorem]{Lemma}
\newtheorem{corollary}[theorem]{Corollary}
\newtheorem{proposition}[theorem]{Proposition}
\newtheorem{definition}[theorem]{Definition}
\newtheorem{remark}[theorem]{Remark}
\newtheorem{example}[theorem]{Example}

\def\<{\langle}
\def\>{\rangle}

\title{Weighted Einstein Connection with Pure Torsion \\
of Nonsymmetric Riemannian Manifold}

\author{Vladimir Rovenski\footnote{
Department of Mathematics,
University of Haifa,
Mount Carmel, 3498838 Haifa, Israel.
\newline
$\phantom.$\quad E-mail: {vrovenski@univ.haifa.ac.il}
}
}

\date{}

\begin{document}

\maketitle

\abstract{
We introduce and study weighted Einstein connections on nonsymmetric Riemannian manifolds, generalizing the Einstein connection of nonsymmetric gravitational theory.  For connections with totally skew-symmetric torsion, purity of the torsion with respect to the structure tensor is shown to be equi\-valent to preservation of the metric part, and the torsion is expressed through the exterior derivative of the skew-symmetric part for every nonzero weight.  The Codazzi case is characterized, and for almost Hermitian structures purity of the torsion is obtained automatically.
As applications, a weak almost Hermitian manifold admitting such a connection with pure torsion is weak nearly K\"ahler and splits locally into nearly K\"ahler factors according to the spectrum of the structure tensor.
A weak metric $f$-manifold
admitting such a connection with pure torsion locally splits off $\mathbb R^s$ (a line factor, resp.), with a similar local decomposition of the contact distribution into nearly K\"ahler factors.


}


\section{Introduction}

Einstein worked on various versions of
the
Nonsymmetric Gravitational Theory (NGT), see~\cite{Ein}, 
intended to unite the
general relativity and the theory of electromagnetism. Beginning in 1950, he used a real nonsymmetric basic (0,2)-tensor $G=g+F$,
whose symmetric part $g$ is associated with gravity, and the skew-symmetric part $F\ne0$ is associated with electromagnetism.
The NGT considers a differentiable manifold $(M,G=g+F)$ equipped with a linear connection $\nabla$
(called an \textit{Einstein connection}) with torsion $T$ satisfying the metricity condition
 $(\nabla_X G)(Y,Z)=-G(T(X,Y),Z)$ for~$X,Y,Z\in\mathfrak{X}_M$.

Recent approaches to modified gravity often rely on differen\-tial geometry, inclu\-ding torsion and non-metricity, as a natural extension of general relati\-vity.
In \cite{IZ1}, conditions for the existence and uniqueness of the Einstein connection with totally skew-symmetric torsion $T(X,Y,Z)=g(T(X,Y),Z)$ were presented, and its explicit expression for an almost contact metric (a.c.m.) structure was given.
\textit{Weak metric structures} \cite{rov-137,RWo-2} generalize  almost Hermitian and a.c.m. structures,
and are ideal for studying $G=g+F$ in NGT with an arbitrary skew-symmetric (0,2)-tensor~$F$.
In \cite{rst-63}, the weak almost Hermitian and
weak a.c.m. structures were first applied to NGT,
and the explicit form of the Einstein connection of such  manifolds was obtained.

\smallskip

Given  a smooth function $\alpha\ne0$ on $M$,
we introduce a new concept,
generalizing Einstein's metricity condition
and called a \textit{weighted Einstein connection},
by the following condition:
\begin{equation}\label{metein0-b}
 (\nabla_X G)(Y,Z)=-\frac\alpha2\,G(T(X,Y),Z)\qquad (X,Y,Z\in\mathfrak{X}_M) .
\end{equation}
The triple $(M,G=g+F,\nabla)$ satisfying \eqref{metein0-b} will be called a \textit{weighted NGT space}.
The structure \eqref{metein0-b} can be seen as a special case of a \textit{weighted quasi-statistical connection}, see~\cite{rst-70},
\begin{equation}\label{eq:GQSM}
 (\nabla_X h)(Y,Z)-(\nabla_Y h)(X,Z)
 =-\alpha\,h(T(X,Y),Z)\qquad (X,Y,Z\in\mathfrak{X}_M),
\end{equation}
where $h\ne0$ is a (0,2)-tensor and $\alpha\in\mathbb R$. Recall the particular cases of the structure \eqref{eq:GQSM}.

 i)  For $\alpha=2$ and $h=g+F$, where
 $g$ is a pseudo-Riemannian metric and $F\ne0$ is skew-symmetric, the triple $(M,h,\nabla)$ generalizes an NGT space \cite{rst-63}.

 ii) For $\alpha=1$ and a non-degenerate $h$, the triple $(M,h,\nabla)$ is called a \textit{quasi-statistical manifold} \cite{matsuzoe2012}, and when $h$ is a pseudo-Riemannian metric, $(M,h,\nabla)$ is called
 a \textit{statistical manifold admitting~torsion}.

iii) For $\alpha=0$ and $h=g$ a pseudo-Riemannian metric, the connection $\nabla$ is called \textit{Codazzi connection}.
 Moreover, if $\nabla$ is  torsion-free, the triple $(M,g,\nabla)$ is called a \textit{statistical manifold}, see~\cite{Amari2016}.

The parameter $\alpha$ in \eqref{eq:GQSM} thus places three classical regimes in a single family: the Einstein metricity condition of nonsymmetric gravitational theory ($\alpha=2$, $h=G$), quasi-statistical manifolds ($\alpha=1$, $h$ non-degenerate \cite{rst-70,matsuzoe2012}), and, as the limiting case $\alpha=0$ with $h=g$, Codazzi connections, which for torsion-free $\nabla$ give statistical manifolds \cite{Amari2016}. The last two belong to information geometry, where a statistical manifold -- a Riemannian metric, typically the Fisher information metric of a family of probability distributions, together with a torsion-free Codazzi connection -- encodes the dual affine structure of Amari \cite{Amari2016}; allowing torsion, or a nonsymmetric tensor $h$, leads to the quasi-statistical setting \cite{rst-70,matsuzoe2012}. Note that $\alpha=0$ is not included in \eqref{metein0-b}, where $\alpha\ne0$ throughout: the link with information geometry is through the common weighted equation \eqref{eq:GQSM}, and \eqref{metein0-b} is a one-parameter deformation of the Einstein condition in that direction. It is therefore natural to ask which features of the Einstein connection persist for general $\alpha\ne0$ and which are specific to $\alpha=2$. We show that the main structural facts are uniform in the weight: for totally skew-symmetric torsion, purity of the torsion with respect to $f$ is equivalent to preservation of $g$ for every $\alpha\ne0$, and then $\nabla^gF=\frac13{\mathrm d}F$ and the torsion is expressed through $\mathrm dF$, the familiar identity $T=-\nabla^gF$ being recovered at $\alpha=2$. The~weight thus deforms the connection without destroying the underlying geometry, which suggests that the weighted condition, rather than its $\alpha=2$ specialization alone, is the structurally stable~object.

For nonsymmetric gravity, the significance of weak metric structures lies in the fact that the skew-symmetric part $F$ of $G=g+F$ need not come from an almost Hermitian or almost contact metric structure: its size relative to $g$ may vary, as one expects of an electromagnetic-type field coupled to gravity.
The tensor $Q=-f^2$ (resp.$Q=-f^2+\eta\otimes\xi$) measures exactly this relative size, and its spectrum describes the anisotropy of $F$ with respect to $g$.
Our results say that, in the weak almost Hermitian and weak almost contact metric cases, a weighted Einstein connection with pure torsion forces this anisotropy to be rigid: $Q$ is parallel, its eigenvalues are constant, and the manifold locally decomposes, according to the spectrum of $Q$, into nearly K\"ahler factors (and a line factor in the contact case), on each of which $F$ is a constant multiple of a nearly K\"ahler fundamental form.  In physical terms, purity of the torsion is a compatibility condition between the gravitational and electromagnetic parts of $G$ which splits the space into independent sectors with constant coupling constants $\lambda_i$; Examples~\ref{ex:product-nk} and~\ref{ex:product-acm} show that such product models, with distinct constants $\lambda_j$, do occur for every $\alpha\ne0$. This extends the picture obtained in \cite{rst-63} for the Einstein connection ($\alpha=2$) to the whole weighted family, and thereby places nonsymmetric gravity and the quasi-statistical and Codazzi geometries of information geometry within a single weighted framework.

\smallskip

Our main goal is to study a nonsymmetric Riemannian manifold $(M,G=g+F)$ equipped with a one-parameter family of linear connections satisfying \eqref{metein0-b} and admitting a totally skew-symmetric torsion.
Our key results show for totally skew-symmetric torsion
that the purity of the torsion, see \eqref{E-f-torsion}, or equivalently, the preservation of $g$, leads to a simplified form of the Nijenhuis tensor and characterizes weak nearly K\" ahler structure.

The paper has nine sections, including the introduction and conclusion.  Section~\ref{sec:prel} collects preliminaries on nonsymmetric Riemannian manifolds.
In Section~\ref{sec:geom03} we introduce weighted Einstein connections and express the covariant derivatives of $g$ and $F$, the exterior derivative ${\rm d}F$, and the Nijenhuis tensor $N_f$ in terms of the torsion.
Section~\ref{sec:geom04} is devoted to connections with totally skew-symmetric torsion: purity of the torsion with respect to $f$ is shown to be equivalent to preservation of $g$, and the torsion is expressed through ${\rm d}F$ for every nonzero weight.
In Section~\ref{sec:geom05} we characterize weighted Einstein--Codazzi connections and show that, for an almost Hermitian structure, purity of the torsion follows automatically.
In Section~\ref{sec:03} we apply these results to weak almost Hermitian ma\-ni\-folds: such a manifold admitting a weighted Einstein connection with pure torsion is weak nearly K\"ahler, the tensor $Q=-f^2$ is parallel, and the manifold locally decomposes, according to the spectrum of $Q$, into a product of nearly K\"ahler factors.
Section~\ref{sec:w.a.c.m} treats weak a.c.m. manifolds: the Reeb vector field is parallel, the contact distribution $\ker\eta$ is involutive, and the manifold locally splits off a line factor and a weak nearly K\"ahler factor, with a further decomposition due to the spectrum of $Q$ on $\ker\eta$.
Section~\ref{sec:weak-f} extends the results of the previous sections for weak metric $f$-manifolds.

\section{Preliminaries}
\label{sec:prel}

The basic (0,2)-tensor of a
nonsymmetric Riemannian manifold
$(M,G=g+F)$ decomposes into two parts, the symmetric part
(pseudo-Riemannian metric) $g(X,Y)=\tfrac12[G(X,Y)+G(Y,X)]$ and the skew-symmetric part (fundamental 2-form) $F(X,Y)=\tfrac12[G(X,Y)-G(Y,X)]$.

A skew-symmetric (1,1)-tensor ${f}$
is defined by
\begin{equation}\label{E-def-f}
 g(X, fY) = F(X,Y)\qquad (X, Y \in \mathfrak{X}_M).
\end{equation}
The Levi-Civita connection $\nabla^g$, a unique symmetric, metric compatible connection, is given by
\begin{align*}
 2\,g(\nabla^g_X Y, Z)=&\,X g(Y,Z)+Y g(X,Z)-Z g(Y,X) \\
&+g([X,Y],Z)- g([X,Z],Y)-g([Y,Z],X).
\end{align*}
Let $\nabla$ be a
connection
with torsion $T(X,Y)=\nabla_XY-\nabla_YX-[X,Y]$ on $M$.
The covariant derivative of an $(0,k)$-tensor $S$
is an $(0,k+1)$-tensor $\nabla S$:
\begin{equation}\label{E-nablaP-S0}
 (\nabla S)(Y,X_{1},\ldots,X_{k}) =
 \nabla_{Y}(S(X_{1},\ldots,X_{k}))
 -\sum\nolimits_{\,i=1}^{k}S(X_{1},\ldots,
 \nabla_{Y}X_{i},\ldots,X_{k}) .
\end{equation}
Using various presentations of tensors, $\nabla^gg=0$, and
\eqref{E-nablaP-S0}, we obtain
\begin{align}\label{important}
\begin{aligned}
 (\nabla^g F)(Z,X,Y) &= (\nabla^g_{Z}\,F)(X,Y) = -g((\nabla^g_Z\,f)X, Y), \\
 (\nabla F)(Z,X,Y) &= (\nabla_{Z}\,F)(X,Y)
  = -g((\nabla_Z\,f)X, Y) -(\nabla_{Z}\,g)(fX,Y).
\end{aligned}
\end{align}
The exterior derivative formula for a 2-form $F$
(without the coefficient 3, unlike \cite{Blair-survey})
\begin{align*}
 {\rm d}F(X,Y,Z) =&\, X(F(Y,Z)) + Y(F(Z,X)) + Z(F(X,Y)) \\
 &-F([X,Y],Z) - F([Z,X],Y) - F([Y,Z],X)
\end{align*}
leads to the identity ${\rm d}F=cyc\,\nabla^gF$,
\begin{align}\label{E-3.3}
 {\rm d}F(X,Y,Z) =
 (\nabla^g_X\,F)(Y,Z)+(\nabla^g_Y\,F)(Z,X)+(\nabla^g_Z\,F)(X,Y).
\end{align}

The {\it difference tensor} $K$ of
$\nabla$ and the Levi-Civita connection $\nabla^g$ is given~by
\begin{equation}\label{eq:contorsion-def}
 K_X Y := \nabla_X Y - \nabla^g_X Y,\qquad
 K(X,Y,Z):=g(K_X Y, Z).
\end{equation}
When $\nabla$ preserves the metric tensor,
they call $K$ the \textit{contorsion tensor}.

\emph{Special connections}, i.e., the symmetric part of $\nabla$
coincides with $\nabla^g$,
are characterized by the property
$K_XY+K_YX=0$, i.e., \(K(X,Y,Z)\) is skew-symmetric in the first two arguments.

\begin{lemma}
 For a pseudo-Riemannian metric $g$ and a linear connection $\nabla$ with torsion $T$ we have
\begin{align}
\label{E-T-K}
 T(X,Y) &= K_XY - K_YX, \\
\label{E-g-K}
 (\nabla_Xg)(Y,Z) &= -K(X,Y,Z) - K(X,Z,Y).
\end{align}
Hence, $\nabla g=0$ if and only if
\(K\) is skew-symmetric in the last two arguments.
\end{lemma}


\begin{proof}
By the definitions of $T$ and $K$ and
$\nabla^g_XY-\nabla^g_YX=[X,Y]$, we get~\eqref{E-T-K},
\[
 T(X,Y)= (\nabla^g_XY+K_XY)-(\nabla^g_YX+K_YX) -[X,Y]
       = K_XY - K_YX.
\]
 We calculate using the definitions \eqref{E-nablaP-S0} and \eqref{eq:contorsion-def},
\begin{align*}
 (\nabla_X\,g)(Y,Z) &= X(g(Y,Z)) - g(\nabla^g_X Y + K_XY, Z) - g(Y, \nabla^g_X Z+ K_XZ)\\
 & = (\nabla^g_X\,g)(Y,Z) - g(K_XY, Z) - g(K_XZ, Y).
\end{align*}
By this and $\nabla^gg=0$, the equality \eqref{E-g-K} is true.
\end{proof}

For a special connection,
$K_XY=-K_YX$ is valid, hence from \eqref{E-T-K} we get $K_XY=\tfrac12\,T(X,Y)$.
For a linear connection $\nabla$ with torsion $T$, the following formulas hold, see \cite[Eqs.~(2.4), (2.6)]{IZ1}:
\begin{align}\label{eq:IZ1}
\notag
 2\,g(\nabla_XY, Z) =&\, 2\,g(\nabla^g_XY, Z)
 +T(X,Y,Z) +T(Z,X,Y) -T(Y,Z,X) \\
 & -(\nabla_X\,g)(Y,Z) -(\nabla_Y\,g)(Z,X) +(\nabla_Z\,g)(Y,X),  \\
 \label{E-3.3-nabla}
 \notag
 {\rm d}F(X,Y,Z) =&\,
 T(X,Y,fZ) +T(Y,Z,fX) +T(Z,X,fY) \\
 &+(\nabla_X\,F)(Y,Z) +(\nabla_Y\,F)(Z,X)
 +(\nabla_Z\,F)(X,Y) ,
\end{align}
where $T(X,Y,Z):=g(T(X,Y),Z)$.
Therefore, \eqref{eq:IZ1} yields
\begin{align*}
\notag
 2\,K(X,Y,Z) =&\, T(X,Y,Z) +T(Z,X,Y) -T(Y,Z,X) \\
 & -(\nabla_X\,g)(Y,Z) -(\nabla_Y\,g)(Z,X)
 +(\nabla_Z\,g)(Y,X) ,
\end{align*}
The Nijenhuis tensor $N_f$ of a (1,1)-tensor $f$ on a smooth manifold $M$ is
\begin{equation*}
 N_f(X,Y)=[fX,fY]+f^2[X,Y]-f[fX,Y]-f[X,fY].
\end{equation*}
The Nijenhuis tensor is skew-symmetric by definition.
The
tensor $N_f$ plays a fundamental role in almost complex (resp. almost para-complex) geometry.
In terms of
$\nabla^g$ and an arbitrary connection $\nabla$ with torsion $T$, expanding the Lie brackets via $\nabla^g$ and $\nabla$ and using \eqref{eq:contorsion-def} and \eqref{E-T-K}, we obtain
\begin{align}\label{4.NN}
\begin{aligned}
 N_f(X,Y) =&\,
 f(\nabla^g_Y\,f)X - (\nabla^g_{fY}\,f)X
 - f(\nabla^g_X\,f)Y  +(\nabla^g_{fX}\,f) Y\\
 =&\,
 f(\nabla_Y\,f)X - (\nabla_{fY}\,f)X
 - f(\nabla_X\,f)Y  +(\nabla_{fX}\,f) Y\\
 &-T(fX,fY)-f^2\,T(X,Y)+f\,T(fX,Y)+f\,T(X,fY) .
\end{aligned}
\end{align}


From \eqref{4.NN} and \eqref{E-T-K} we obtain
\begin{align}\label{4.NN-1}
\notag
 g(N_f(X,Y),Z) =&\,-g((\nabla^g_Y\,f)X, fZ) -g((\nabla^g_{fY}\,f)X, Z) +g((\nabla^g_X\,f)Y, fZ) \\
\notag
 =&\,g((\nabla^g_{fX}\,f)Y, Z) -g((\nabla_Y\,f)X, fZ) -g((\nabla_{fY}\,f)X, Z)  \\
\notag
 &+g((\nabla_X\,f)Y, fZ) +g((\nabla_{fX}\,f)Y, Z)+K(Y,fX,fZ)\\
\notag
 &+K(Y,X,f^2Z) +K(fY,fX,Z)+K(fY,X,fZ) \\
 & -K(X,fY,fZ)-K(X,Y,f^2Z) -K(fX,fY,Z) -K(fX,Y,fZ).
\end{align}

\section{Weighted Einstein connection}
\label{sec:geom03}

Here, we investigate
a weighted Einstein connection with $\alpha\ne0$, see \eqref{metein0-b}, on a nonsymmetric Riemannian mani\-fold $(M,G=g+F)$.

The following (0,3)-tensor is skew-symmetric on the first two arguments:
\begin{equation}\label{E-tensorS}
 S(X,Y,Z):=T(X,Y,\,Z+fZ) .
\end{equation}

\begin{lemma}
For a weighted Einstein connection $\nabla$ with torsion $T$ on $(M,G=g+F)$, we have
\begin{align}
\label{genconein}
 \notag
 2\,g(\nabla_XY,Z) =&\, 2\,g(\nabla^g_XY,Z)
 +T(X,Y,Z)-T(Z,X,fY)+T(Y,Z,fX)  \\
 &+\frac{\alpha-2}2\big[ T(Y,Z,X+{f}X) -T(Z,X,Y+{f}Y) \big],\\
\label{ein6}
\notag
 \frac4\alpha\,(\nabla_X\,g)(Y,Z)
=&\,S(Z,X,Y)-S(X,Y,Z) \\
=&\,T(Z,X,\,Y+fY) -T(X,Y,\,Z+fZ) , \\
\label{ein5}
\notag
 \frac4\alpha\,(\nabla_Z\,F)(X,Y)
=&\,-S(Z,X,Y)-S(Y,Z,X)\\
=&\,- T(Z,X,\,Y+fY) - T(Y,Z,\,X+fX) , \\
\label{ein8}
{\rm d}F(X,Y,Z)=&\,-\frac{\alpha}2\,cyc\,T(X,Y,Z)
 -\frac{\alpha-2}2\,cyc\,T(X,Y,fZ),
\end{align}
\begin{align}
\label{4.NN-2}
\notag
& g(N_f(X,Y),Z) =T(X,Y,fZ)+T(fX,fY,fZ)
+\frac12\Big[T(X,fY,Z+f^2Z)\\
\notag
&\hskip-3mm
-T(X,fZ,Y-f^2Y) +T(fX,Y,Z+f^2Z)-T(fX,Z,Y-f^2Y) \\
\notag
&\hskip-3mm
+T(Y,fZ,X-f^2X)+T(fY,Z,X-f^2X)\Big]
+\frac{\alpha-2}{4}\,\big[T(X,fY,Z+f^2Z) \\
\notag
&\hskip-3mm
-T(X,fZ,Y-f^2Y) +T(fX,Y,Z{+}f^2Z){-}T(fX,Z,Y{-}f^2Y) \\
\notag
&\hskip-3mm{+{+}T(Y,fZ,X{-}f^2X) }T(fY,Z,X{-}f^2X)T(X,Y,fZ{+}f^2Z){+}T(X,fY,fZ)\\
&\hskip-3mm
+2\,\big[T(fX,Y,fZ){+}T(fX,fY,Z{+}fZ)\big] \big].
\end{align}
\end{lemma}

\begin{proof}
We rewrite \eqref{metein0-b}, using \eqref{E-def-f} and \eqref{E-tensorS}, in the form
\begin{equation}\label{metricityeqq}
 \frac2\alpha\,(\nabla_X(g+F))(Y,Z) = -S(X,Y,Z).
\end{equation}
Separating symmetric and skew-symmetric parts
(with respect to $Y$ and $Z$) of \eqref{metricityeqq},
we express the covariant derivatives $\nabla g$ in  \eqref{ein6} and $\nabla F$ in \eqref{ein5} in terms of the (0,3)-torsion tensor.
Substituting \eqref{ein6} into \eqref{eq:IZ1} yields \eqref{genconein}.
Using \eqref{ein5} and \eqref{E-3.3-nabla}, we express ${\rm d}F$ in terms of cyclic sums $T$ and~$\nabla F$
\begin{align}\label{E-cyc-dF}
 {\rm d}F(X,Y,Z)=cyc\,T(X,Y,fZ)+cyc\,(\nabla F)(X, Y,Z).
\end{align}
Taking the cyclic sum in \eqref{ein5}, we get
$cyc\,(\nabla F)=-\frac\alpha2\,cyc\,S$.
Substituting this into \eqref{E-cyc-dF}, yields
\eqref{ein8}.
According to \eqref{genconein}, which generalizes \cite[Eq.~(3.7)]{IZ1}, the difference and the torsion ten\-sors of a weighted Einstein connection $\nabla$ are expressed linearly in terms of each~other using
\eqref{E-T-K}~and
\begin{align}\label{E-tordfnew}
\notag
 2\,K(X,Y,Z)=&\, T(X,Y,Z)-T(Z,X,fY)+T(Y,Z,fX) \\
 &+\frac{\alpha-2}2\big[T(Y,Z,X+{f}X)-T(Z,X,Y+{f}Y) \big].
\end{align}
Using \eqref{important}, \eqref{ein6}, \eqref{ein5} and \eqref{E-tordfnew} in \eqref{4.NN-1}, we express $N_f$ through $T$ by the formula \eqref{4.NN-2}.
\end{proof}

\begin{remark}\rm
For $\alpha=2$, \eqref{4.NN-2} coincides with
\cite[Eq.~(3.9)]{IZ1}:
\begin{align*}
\notag
g(N_f(X,Y),Z) =&\,-{\rm d}F(X,Y,fZ) -\frac12\,{\rm d}F(fX,Y,Z) -\frac12\,{\rm d}F(X,fY,Z)\\
\notag
&{-}\frac12\big[T(Y,Z,fX){+}T(Z,X,fY) +T(Y,fZ,X) +T(fZ,X,Y)\\
\notag
& -T(X,fY,f^2Z)-T(fX,Y,f^2Z)\big]
{+}T(fX,fY,fZ)\\
& -\frac12\big[T(fY,Z,f^2X)+T(Z,fX,f^2Y)+T(Y,fZ,f^2X) +T(fZ,X,f^2Y)\big] ,
\end{align*}
in which ${\rm d}F$-terms are replaced using
\eqref{ein8}.
\end{remark}


\begin{proposition}
For a weighted Einstein connection $\nabla$ with torsion $T$, we~have
\begin{align}\label{2.7^*}
\notag
 2(\nabla^g_X F)(Y,Z) =&-T(X,Y,Z) {-}T(Z,X,Y)
 -T(fZ,X,fY) -T(X,fY,fZ)  \\
\notag
 & +T(Y,fZ,fX) {+}T(fY,Z,fX)
 {+}\frac{\alpha-2}2\big[ T(Y,fZ,X+fX) \\
\notag
 &-T(fZ,X,Y+fY)  -T(Z,X,Y{+}fY) {-} T(X,Y,Z{+}fZ) \\
 & {+} T(fY,Z,X{+}fX) {-} T(X,fY,Z{+}fZ) \big] .
\end{align}
\end{proposition}

\begin{proof} 
By \eqref{E-nablaP-S0},
$(\nabla_X F)(Y,Z)=X(F(Y,Z))-F(\nabla_XY,Z)-F(Y,\nabla_XZ)$.
This,
\eqref{eq:contorsion-def} and \eqref{E-def-f}, yield
\begin{align*}
\notag
(\nabla_X F)(Y,Z)
&= X\big(F(Y,Z)\big)- F(\nabla^g_X Y + K_XY, Z)- F(Y, \nabla^g_X Z + K_XZ)\\
&=(\nabla^g_X F)(Y,Z)- K(X,Y,fZ) +K(X,Z,fY) .
\end{align*}
Applying \eqref{ein5} and \eqref{E-tordfnew} to  the previous equation, we obtain \eqref{2.7^*}.
\end{proof}

The following result
provides an equivalence between the weighted Einstein metricity condition and symmetries of the structural tensors.

\begin{lemma}
For a weighted Einstein connection $\nabla$ on $(M,G=g+F)$, we have equivalent conditions

\smallskip
{\rm (i)} \ $K(X,Y,Z)=-K(X,Z,Y)$,
\qquad
{\rm (ii)} \ $(\nabla_X F)(Y,Z)=-(\nabla_Y F)(X,Z)$,\qquad
\end{lemma}

\begin{proof}
The equations \eqref{ein6} and \eqref{ein5} yield
\begin{align}\label{ein7}
 (\nabla_Z\,g)(X, Y) = (\nabla_X F)(Y,Z) +(\nabla_Y F)(X,Z).
\end{align}
By \eqref{ein7} and \eqref{E-g-K},
the conditions (i) and (ii) are equivalent.
\end{proof}

The following natural and powerful concept plays an important role in our main results.

\begin{definition}[\cite{salimov2013}]\rm
A $(0,k)$-tensor $B$, $k\geq2$, is called
\textit{pure tensor with respect to} (1,1)-tensor $\psi$, if
\[
B(\psi X_1,X_2,\ldots,X_k)
=B(X_1,\psi X_2,\ldots,X_k)
=\ldots
=B(X_1,X_2,\ldots,\psi X_k) .
\]
\end{definition}

\begin{lemma}
Let a weighted Einstein connection $\nabla$
have a pure torsion with respect to~$f$:
\begin{align}\label{E-f-torsion}
 T(fX, Y,Z) = T(X,fY,Z) = T(X,Y,fZ) .
\end{align}
Then ${\rm d}F$ and $\nabla^g F$ are also pure with respect to $f:$
\begin{align}\label{E-Q-T-conditiondF}
 & {\rm d}F(fX, Y,Z) = {\rm d}F(X,fY,Z) = {\rm d}F(X,Y,fZ), \\
\label{E-Q-T-conditionF}
 & (\nabla^g F)({fX}, Y,Z) =(\nabla^g F)(X,{fY},Z)=(\nabla^g F)(X,Y,{fZ}).
\end{align}
\end{lemma}

\begin{proof}
By \eqref{E-f-torsion} and \eqref{ein8}, we obtain
\eqref{E-Q-T-conditiondF}. Using \eqref{E-f-torsion} and \eqref{2.7^*}, we get~\eqref{E-Q-T-conditionF}.
\end{proof}

\section{Weighted Einstein connection with skew-torsion}
\label{sec:geom04}

We discuss symmetries of the tensor $K$
of a weighted Einstein connection.

i)~Assuming the skew-symmetry of $K_X$,
i.e., $\nabla g=0$,
see \eqref{E-g-K}, using \eqref{E-tordfnew} and $\alpha\ne0$ we obtain
\begin{align}\label{E-cond-E2}
 T(X,Y,Z+fZ) = T(Z,X,Y+fY) .
\end{align}
Using \eqref{E-cond-E2} in \eqref{ein5},
we obtain
 $\frac2\alpha\,(\nabla_X F)(Y,Z)= -T(X,Y,Z+fZ)$.

ii) Assuming the property $K_XY=-K_YX$ (of special connections)
using \eqref{E-tordfnew}, we obtain
\begin{align*}
 T(Y,Z,fX) - T(Z,X,fY) =
 \frac{\alpha-2}2 \big[T(Z,X,Y+{f}Y)-T(Y,Z,X+{f}X)\big] ,
\end{align*}
which can be rewritten as
\begin{align*}
 T(Y,Z,P_1X) = T(Z,X,P_1Y),\qquad
 P_1:=\alpha\,f+(\alpha-2)\,I.
\end{align*}
If $g>0$ and $\alpha\ne2$, then $P_1$ is non-degenerate; if
$\alpha=2$, then $P_1=2f$, so non-degeneracy of $P_1$ is that of $f$. For indefinite $g$, non-degeneracy of $P_1$ is assumed separately.

\begin{theorem}
For a special weighted Einstein connection
on $(M,G=g+F)$ with a real $\alpha\not\in\{0,2\}$, $g>0$ and pure $T$ with respect to $f$, the torsion is totally skew-symmetric and is
determined by
\begin{equation}\label{tordfnew-sp}
 T(X,Y,P_2Z) = -\frac23\,{\rm d}F(X,Y,Z),\qquad P_2=\alpha\,I+(\alpha-2)f.
\end{equation}
\end{theorem}

\begin{proof}
For a special connection, (ii) above gives
\begin{equation*}
T(Y,Z,P_1X)=T(Z,X,P_1Y),\qquad P_1=\alpha f+(\alpha-2)I .
\end{equation*}
Since $g>0$ and $\alpha\ne2$, $P_1$ is non-degenerate:
$g(X,P_1X)=(\alpha-2)\|X\|^2$.  By~purity of $T$,
\[
T(U,V,P_1W)=\alpha T(U,V,fW)+(\alpha-2)T(U,V,W)=T(P_1U,V,W)
\]
for all $U,V,W$.  Hence, with
$\Delta(X,Y,Z)=T(X,Y,Z)-T(Y,Z,X)$,
\[
T(P_1X,Y,Z)=T(X,Y,P_1Z)=T(Y,Z,P_1X),
\]
where the last equality is the identity above with
$(X,Y,Z)$ replaced by $(Z,X,Y)$,
i.e. $\Delta(P_1X,Y,Z)=0$.  Since $P_1$ is invertible, $\Delta=0$, holds, i.e.\ $T(X,Y,Z)=T(Y,Z,X)$, and together with the skew-symmetry
of $T$ in the first two arguments this shows that $T$ is
totally skew-symmetric. Now \eqref{ein8}~reads
\[
{\rm d}F(X,Y,Z)=-\frac\alpha2\operatorname{cyc}T(X,Y,Z)
-\frac{\alpha-2}2\operatorname{cyc}T(X,Y,fZ).
\]
Total skew-symmetry gives $\operatorname{cyc}T(X,Y,Z)=3\,T(X,Y,Z)$,
and total skew-symmetry
with purity gives
$T(Y,Z,fX)=T(Z,X,fY)=T(X,Y,fZ)$, whence
$\operatorname{cyc}T(X,Y,fZ)=3\,T(X,Y,fZ)$.  Therefore
\[
{\rm d}F(X,Y,Z)=-\frac32\,\bigl[\alpha T(X,Y,Z)
+(\alpha-2)T(X,Y,fZ)\bigr] =-\frac32\,T(X,Y,P_2Z),
\]
which is \eqref{tordfnew-sp}.
\end{proof}


\begin{proposition}
Let the difference tensor of a weighted Einstein connection $\nabla$
be totally skew-symmet\-ric.  Then $\nabla g=0$, the torsion $T$ is totally skew-symmetric and pure with respect to~$f$.
\end{proposition}

\begin{proof}
Since the tensor $K(X,Y,Z)$ is totally skew-symmetric, by \eqref{E-g-K} we have $\nabla g=0$ and $T=2\,K$ is also totally skew-symmetric.
Purity of $T$ with respect to $f$ is then immediate from \eqref{E-cond-E2}. 
\end{proof}



The next result complements \cite[Theorem~2.4]{rst-63} and \cite[Theorem~3.1]{IZ1}.

\begin{theorem}\label{Pr-2.7}
Let $(M,G=g+F)$ be a nonsymmetric Riemannian manifold and let
$\nabla$ be a weighted Einstein connection with $\alpha\ne0$ and
totally skew-symmetric torsion $(0,3)$-tensor $T$. Then $\nabla$
has a pure torsion,
see \eqref{E-f-torsion}, if and only if it
preserves the symmetric part of $G$, i.e.\ $\nabla g=0$. In this case,
\begin{align}\label{E-skew-gT}
 \nabla_X Y -\nabla^g_X Y &= \frac12\,T(X,Y), \\
\label{E-skew-FT}
(\nabla^g_XF)(Y,Z)&=\frac13\,\mathrm{d}F(X,Y,Z)
=-\frac{\alpha}{2}\,T(X,Y,Z){-}\frac{\alpha-2}{2}\,T(X,Y,fZ),
\end{align}
that is, $T(X,Y,PZ)=-\frac23\,{\rm d}F(X,Y,Z)$
with $P=\alpha\,I+(\alpha-2)f$,
and
\begin{align}\label{Eq-2.27a}
 {\rm (i)}~(\nabla^g_Xf)Y
 &=\frac{\alpha}{2}\,T(X,Y)+\frac{\alpha-2}{2}\,T(X,fY),
\\
\label{Eq-2.27b}
 {\rm (ii)}~g(N_f(X,Y),Z)
 &=-\frac43\,\mathrm{d}F(X,Y,fZ) \notag\\
 &=2\alpha\,T(X,Y,fZ)+2(\alpha-2)T(X,Y,f^2Z).
\end{align}
\end{theorem}

\begin{proof}
By \eqref{ein6} and $\alpha\ne0$, $\nabla g=0$ if and only if
$S(Z,X,Y)=S(X,Y,Z)$ for all $X,Y,Z$, where
$S(X,Y,Z)=T(X,Y,Z)+T(X,Y,fZ)$. Since $T$ is totally
skew-symmetric, $T(Z,X,Y)=T(X,Y,Z)$; hence $\nabla g=0$ if and
only if
\[
T(Z,X,fY)=T(X,Y,fZ)\qquad\text{for all }X,Y,Z.
\]
Cyclically permuting, this is
$T(X,Y,fZ)=T(Y,Z,fX)=T(Z,X,fY)$, which, by the total
skew-symmetry of $T$, is equivalent
to \eqref{E-f-torsion}.
This proves the equivalence.

Let \eqref{E-f-torsion} hold, so that $\nabla g=0$ and $S$ is a 3-form.
From \eqref{E-tordfnew} we obtain $2\,K(X,Y,Z)=T(X,Y,Z)$.
Next, we simplify \eqref{2.7^*}. In the
$\frac{\alpha-2}{2}$-block, four terms cancel in pairs by the
cyclicity of $S$:
\[
T(Y,fZ,X+fX)-T(fZ,X,Y+fY)=S(Y,fZ,X)-S(fZ,X,Y)=0,
\]
\[
T(fY,Z,X+fX)-T(X,fY,Z+fZ)=S(fY,Z,X)-S(X,fY,Z)=0,
\]
and the remaining two terms give
$T(Z,X,Y+fY)+T(X,Y,Z+fZ)=2\,S(X,Y,Z)$.
Moreover, by the purity and total skew-symmetry of $T$, each of
the four terms with two $f$'s in \eqref{2.7^*} equals
$T(X,Y,f^2Z)$; hence, with their signs, they cancel. Since also
$T(Z,X,Y)=T(X,Y,Z)$ and $S(X,Y,Z)=T(X,Y,Z)+T(X,Y,fZ)$,
\eqref{2.7^*} reduces to
\begin{equation}\label{nabla-g-F-pure}
(\nabla^g_XF)(Y,Z)
=-\frac{\alpha}{2}\,T(X,Y,Z)-\frac{\alpha-2}{2}\,T(X,Y,fZ).
\end{equation}
The right-hand side is totally skew-symmetric in $X,Y,Z$:
indeed, $(X,Y,Z)\mapsto T(X,Y,fZ)$ is skew-symmetric in $X,Y$
and invariant under cyclic permutations by purity. Hence, by
\eqref{E-3.3},
$\mathrm{d}F(X,Y,Z)=3(\nabla^g_XF)(Y,Z)$, which together with
\eqref{nabla-g-F-pure} gives the stated formula
\eqref{E-skew-FT} for $(\nabla^g_XF)(Y,Z)$.

(i) By \eqref{important},
$g\big((\nabla^g_Xf)Y,Z\big)=-(\nabla^g_XF)(Y,Z)$ is true; hence
\eqref{nabla-g-F-pure} gives
\[
g\big((\nabla^g_Xf)Y,Z\big)
=\frac{\alpha}{2}T(X,Y,Z)+\frac{\alpha-2}{2}T(X,Y,fZ).
\]
Since $T(X,Y,fZ)=T(X,fY,Z)$ by purity, this is
\eqref{Eq-2.27a}.

(ii) Put
$B(U,V,W)=g\big((\nabla^g_Uf)V,W\big)
=\frac{\alpha}{2}T(U,V,W)+\frac{\alpha-2}{2}T(U,V,fW)$
by (i). Using the expression for $N_f$ in terms of $\nabla^gf$
in \eqref{4.NN}, we obtain
\[
g(N_f(X,Y),Z)
=-B(Y,X,fZ)-B(fY,X,Z)+B(X,Y,fZ)+B(fX,Y,Z).
\]
By the purity and total skew-symmetry of $T$, each of the four
terms on the right equals
$\frac{\alpha}{2}\,T(X,Y,fZ)
+\frac{\alpha-2}{2}\,T(X,Y,f^2Z)$.
Hence
\[
g(N_f(X,Y),Z)=2\alpha\,T(X,Y,fZ)+2(\alpha-2)T(X,Y,f^2Z).
\]
On the other hand, by \eqref{nabla-g-F-pure} with $Z$ replaced by $fZ$,
\[
 \mathrm{d}F(X,Y,fZ)=3(\nabla^g_XF)(Y,fZ)
 {=}-\frac{3\,\alpha}{2}\,T(X,Y,fZ)-\frac{3\,(\alpha-2)}{2}\,T(X,Y,f^2Z),
\]
so $g(N_f(X,Y),Z)=-\frac43\,\mathrm{d}F(X,Y,fZ)$, which is \eqref{Eq-2.27b}.
\end{proof}

\begin{remark}\rm
By \eqref{Eq-2.27a} and \eqref{E-f-torsion},
$(\nabla^g_X f)X =\frac{\alpha}2\,T(X,X) +\frac{\alpha-2}2\,T(X,fX)=0$ holds, which corresponds to weak nearly K\"ahler
structure (see Section~\ref{sec:03}).
\end{remark}

\section{Weighted Einstein-Codazzi connection}
\label{sec:geom05}

A linear connection $\nabla$ on a pseudo-Riemannian manifold $(M,g)$ is called a \textit{Codazzi connection}
if the tensor $\nabla g$ is completely symmetric in all three variables, see \cite{rst-70}, that is,
\begin{equation*}
 (\nabla_Z\,g)(X,Y) = (\nabla_X\,g)(Z,Y) = (\nabla_Y\,g)(X,Z).
\end{equation*}

A Codazzi connection $\nabla$ on a pseudo-Riemannian manifold $(M,g)$ is uniquely determined by its torsion tensor $T$ and the derivative of metric $\nabla g$ by the equation,
see \cite[Eq.~(2.5)]{IZ1} and \cite[Eq.~(26)]{rst-70},
\begin{align*}
 2\,g(\nabla_XY,Z) =&\, 2\,g(\nabla^g_XY,Z)
 + T(X,Y,Z) + T(Z,X,Y)-T(Y,Z,X) \\
 & - (\nabla_X\,g)(Y,Z) .
\end{align*}
For a Codazzi connection $\nabla$ on a nonsymmetric Riemannian manifold $(M,G=g+F)$, we have
\begin{align*}
 2\,(\nabla_XF)(Y,Z) =&\, 2(\nabla^g_XF)(Y,Z) -T(X,Y,fZ)-T(fZ,X,Y)+T(Y,fZ,X)-T(Z,X,fY) \\
 & -T(X,fY,Z) +T(fY,Z,X) -(\nabla_Z\,g)(fY,X) +(\nabla_Y\,g)(fZ,X).
\end{align*}

Connections on a nonsymmetric Riemannian manifold $(M,G=g+F)$ that are simultaneously weighted Einstein and Codazzi connections, will be called \textit{weighted Einstein-Codazzi connections}.
For~$\alpha=2$, the above definition gives the Einstein-Codazzi connections that were studied in \cite{rst-70}.


\begin{lemma}[\cite{rst-70}]\label{L-2S}
Let $\nabla$ be a connection with torsion $T$ on $(M,G=g+F)$. Then the $(0,3)$-tensor $S(X,Y,Z)=T(X,Y,Z+fZ)$, see \eqref{E-tensorS}, is a $3$-form if and only if
\begin{equation}\label{E-EinCodT}
 2\,S(X,Y,Z)-S(Z,X,Y)-S(Y,Z,X)=0.
\end{equation}
\end{lemma}

\begin{proposition}\label{P-08}
A weighted Einstein connection $\nabla$ on $(M,G=g+F)$ with $\alpha\ne 0$ is a Codazzi connection if and only if the tensor $S(X,Y,Z)=T(X,Y,Z+fZ)$ is a $3$-form. In this~case,
\begin{equation}\label{eq:EinCodT}
 T(X,Y,Z+fZ) = T(Z,X,Y+fY).
\end{equation}
\end{proposition}

\begin{proof}
Interchanging $X$ and $Y$ in \eqref{ein6} gives
\[
 \frac{4}{\alpha}\,(\nabla_Y\,g)(X,Z) = S(Z,Y,X)-S(Y,X,Z).
\]
Subtracting \eqref{ein6} from this equality and using the
skew-symmetry of $S$ in its first two arguments, gives
\[
\begin{aligned}
\frac{4}{\alpha}\big[(\nabla_Y\,g)(X,Z)&-(\nabla_X\,g)(Y,Z)\big] \\
&= S(Z,Y,X)-S(Y,X,Z) -S(Z,X,Y)+S(X,Y,Z)\\
&= 2\,S(X,Y,Z)-S(Z,X,Y)-S(Y,Z,X).
\end{aligned}
\]
The previous equation shows that
$(\nabla_Y\,g)(X,Z)=(\nabla_X\,g)(Y,Z)$
(that is, $\nabla$ is a Codazzi connection) if and only if \eqref{E-EinCodT} is true. By Lemma~\ref{L-2S}, the latter condition is equivalent to $S$ being a 3-form. In~this case, \eqref{eq:EinCodT} is true.
\end{proof}

\begin{remark}\label{R-5.3}\rm
Proposition~\ref{P-08} implies the equivalent conditions for a weighted Einstein connection:

\smallskip\centerline{
$\nabla$ is Codazzi $\quad\Longleftrightarrow\quad$
$S$ is a 3-form $\quad\Longleftrightarrow\quad$
$\nabla g=0$.
}

\smallskip\noindent
Indeed, if $S$ is a 3-form, then by \eqref{ein6},
\begin{equation*}
 \frac{4}{\alpha}(\nabla_X\,g)(Y,Z)=S(Z,X,Y)-S(X,Y,Z)=0,
\end{equation*}
that is, $\nabla g=0$. Conversely, if $\nabla g=0$, then by \eqref{ein6}, $S(Z,X,Y)=S(X,Y,Z)$. Together with the skew-symmetry of $S$ in the first two arguments, this means that $S$ is a 3-form.
\end{remark}

\begin{proposition}
Let $\nabla$ be a weighted Einstein--Codazzi connection with torsion $T$ and $\alpha\ne 0$ on $(M,G=g+F)$. Then $\nabla g=0$, and \eqref{2.7^*} simplifies~to
\begin{equation}\label{EinCod-nablaF}
\begin{aligned}
 & 2(\nabla^g_XF)(Y,Z)=-(\alpha-2)T(X,Y,Z+fZ){-}T(X,Y,Z){-}T(Z,X,Y) \\
 &-T(fZ,X,fY)-T(X,fY,fZ)+T(Y,fZ,fX)+T(fY,Z,fX) .
\end{aligned}
\end{equation}
\end{proposition}

\begin{proof}
By Proposition~\ref{P-08}, the tensor $S$ is a 3-form; hence, by \eqref{ein6}, $\nabla g=0$, see Remark~\ref{R-5.3}. We~simplify the $\frac{\alpha-2}{2}$-terms in \eqref{2.7^*} using the cyclicity of $S$. Indeed,
\begin{align*}
T(Y,fZ,X+fX)-T(fZ,X,Y+fY) &=S(Y,fZ,X)-S(fZ,X,Y)=0, \\
T(fY,Z,X+fX)-T(X,fY,Z+fZ) &=S(fY,Z,X)-S(X,fY,Z)=0,
\end{align*}
while the remaining two terms give
\begin{align*}
 -T(Z,X,Y+fY)-T(X,Y,Z+fZ) &=-S(Z,X,Y)-S(X,Y,Z)=-2S(X,Y,Z).
\end{align*}
Thus the
$\frac{\alpha-2}{2}$-block in \eqref{2.7^*} reads
$-(\alpha-2)S(X,Y,Z)$, which yields \eqref{EinCod-nablaF}.
\end{proof}

\begin{remark}
Using $S(Y,fZ,X)=S(fZ,X,Y)$ and $S(X,fY,Z)=S(fY,Z,X)$ once more, the four terms with two $f$'s in \eqref{EinCod-nablaF} can be rewritten as
\begin{align*}
-T(fZ,X,fY)+T(Y,fZ,fX)&=T(fZ,X,Y)-T(Y,fZ,X), \\
-T(X,fY,fZ)+T(fY,Z,fX)&=T(X,fY,Z)-T(fY,Z,X),
\end{align*}
so \eqref{EinCod-nablaF} is equivalent to
\begin{equation*}
\begin{aligned}
2(\nabla^g_XF)(Y,Z)
={}&-(\alpha-2)T(X,Y,Z+fZ)
-T(X,Y,Z)-T(Z,X,Y)\\
&+T(fZ,X,Y){-}T(Y,fZ,X){+}T(X,fY,Z){-}T(fY,Z,X).
\end{aligned}
\end{equation*}
\end{remark}

The following theorem  explicitly presents the weighted Einstein connection of an \emph{almost Hermitian manifold}, that is a pseudo-Riemannian manifold $(M^{2n},g)$ endowed with a (1,1)-tensor $f$ such that
\begin{align*}
 f^2=-I,\qquad g(X,fY)=-g(fX,Y),\qquad g(fY,fZ)=g(Y,Z) .
\end{align*}

\begin{theorem}
Let $\nabla$ be a weighted Einstein--Codazzi connection with torsion $T$ and $\alpha\ne 0$ on an almost Hermitian manifold considered as $(M,G=g+F)$ with $F(X,Y)=g(X,fY)$.
Then
\[
S(X,fY,fZ)=-S(X,Y,Z)\qquad (X,Y,Z\in\mathfrak{X}_M),
\]
where $S(X,Y,Z)=T(X,Y,Z+fZ)$. Moreover, $T$ is totally
skew-symmetric and pure with respect to $f$, i.e.
\eqref{E-f-torsion}
holds, and
\begin{align}\label{EinCod-T-formula}
\notag
(\nabla^g_XF)(Y,Z)
&=-T(X,Y,Z)-\frac{\alpha-2}{2}\,T(X,Y,Z+fZ),
\\
T(X,Y,PZ)&=-\frac23\,\mathrm{d}F(X,Y,Z),
\end{align}
where $P=\alpha I+(\alpha-2)f$. In particular, for $\alpha=2$, we have $T=-\nabla^gF$
as $(0,3)$-tensors.
\end{theorem}

\begin{proof}
By Proposition~\ref{P-08}, the tensor $S$ is a 3-form, and by Remark~\ref{R-5.3}, $\nabla g=0$. Hence \eqref{ein5} gives
\begin{equation}\label{EinCod-nablaF-S}
 (\nabla_XF)(Y,Z)=-\frac{\alpha}{2}\,T(X,Y,Z+fZ).
\end{equation}
Since $F(Y,Z)=g(Y,fZ)$ and $\nabla g=0$, we have
$(\nabla_XF)(Y,Z)=g\big(Y,(\nabla_Xf)Z\big)$.
Differentiating the identity $f^2=-I$ with respect to $\nabla$, we obtain $(\nabla_Xf)f+f(\nabla_Xf)=0$.
Moreover, we have
\[
\begin{aligned}
(\nabla_XF)(fY,fZ)
&
=g\big(fY,(\nabla_Xf)fZ\big)
=g\big(fY,-f(\nabla_Xf)Z\big)\\
&=-g\big(Y,(\nabla_Xf)Z\big)
=-(\nabla_XF)(Y,Z).
\end{aligned}
\]
Applying \eqref{EinCod-nablaF-S} to both sides and using
$\alpha\ne0$ yields
\begin{equation}\label{S-fYfZ}
S(X,fY,fZ)=-S(X,Y,Z).
\end{equation}
Replacing $Z$ by $fZ$ in \eqref{S-fYfZ} and using $f^2=-I$ gives $S(X,fY,Z)=S(X,Y,fZ)$; by the cyclicity of the 3-form $S$, it follows that $S$ is pure with respect to $f$:
\begin{equation}\label{S-pure}
S(fX,Y,Z)=S(X,fY,Z)=S(X,Y,fZ).
\end{equation}
Furthermore,
\[
\begin{aligned}
S(X,Y,Z)=T(X,Y,Z)+T(X,Y,fZ),\\
S(X,Y,fZ)=T(X,Y,fZ)-T(X,Y,Z),
\end{aligned}
\]
whence
\begin{equation}\label{T-via-S}
T(X,Y,Z)=\frac12\big[S(X,Y,Z)-S(X,Y,fZ)\big].
\end{equation}
By \eqref{S-pure} and the skew-symmetry of $S$,
$S(X,Z,fY)=-S(X,Y,fZ)$; hence \eqref{T-via-S} gives
$T(X,Z,Y)=-T(X,Y,Z)$. Together with the skew-symmetry of $T$ in
its first two arguments, this shows that $T$ is totally
skew-symmetric.
Moreover, since $S$ is a $3$-form, $S(X,Y,Z)=S(Y,Z,X)$ gives
\[
T(X,Y,Z)+T(X,Y,fZ)=T(Y,Z,X)+T(Y,Z,fX).
\]
By the total skew-symmetry of $T$, the first terms on the two
sides are equal, hence $T(X,Y,fZ)=T(Y,Z,fX)=T(Z,X,fY)$.
Using the total skew-symmetry once more, we obtain
that
\eqref{E-f-torsion} holds.

By the total skew-symmetry and purity of $T$ and $f^2=-I$, each of the four terms with two $f$'s in
\eqref{EinCod-nablaF} equals $-T(X,Y,Z)$; for instance,
$T(X,fY,fZ)=T(X,Y,f^2Z)=-T(X,Y,Z)$. Hence these four terms cancel, and since $T(Z,X,Y)=T(X,Y,Z)$, \eqref{EinCod-nablaF} reduces to
\[
 2(\nabla^g_XF)(Y,Z)=-2\,T(X,Y,Z)-(\alpha-2)S(X,Y,Z),
\]
which is the first formula in \eqref{EinCod-T-formula}. Taking the cyclic sum over $X,Y,Z$ and using \eqref{E-3.3} together with the total skew-symmetry of $T$ and $S$, we get
\[
 \mathrm{d}F(X,Y,Z)=-3\,T(X,Y,Z)-\frac{3\,(\alpha-2)}{2}S(X,Y,Z).
\]
Since $S(X,Y,Z)=T(X,Y,Z)+T(X,Y,fZ)$, this gives
\[
 T(X,Y,PZ)=\alpha\,T(X,Y,Z)+(\alpha-2)T(X,Y,fZ)
=-\frac23\,\mathrm{d}F(X,Y,Z),
\]
the 2nd formula in \eqref{EinCod-T-formula}.
For $\alpha=2$, the 1st formula reduces to $T(X,Y,Z)=-(\nabla^g_XF)(Y,Z)$.
\end{proof}

\section{Weak almost Hermitian manifolds}
\label{sec:03}

In this section, we consider a weak almost Hermitian manifold
as a nonsymmetric Riemannian manifold \((M, G = g + F)\) with a non-degenerate $F$ and a weighted Einstein's connection $\nabla$ with totally skew-symmetric torsion,
and assume that the torsion $T$ is pure with respect to $f$, that is, \eqref{E-f-torsion} is~true.

A \textit{weak almost Hermitian manifold}
$M(f, Q, g)$, see \cite{rov-137}, is a Riemannian manifold $(M, g)$ of dimension $n\,(= 2m \geq 4)$ endowed with
non-singular endomorphisms: $f$ (skew-symmetric) and $Q$ (self-adjoint), and the fundamental 2-form \(F\) such that the following conditions are valid:
\begin{equation*}
 f^2 = -Q, \quad g(fX, fY) = g(QX, Y),
\quad F(X,Y)=g(X,fY).
\end{equation*}
From $f^2=-Q$ we conclude that $f$ commutes with $Q$,
hence $F(X, QY) = F(QX, Y)$.

A weak almost Hermitian manifold is said to be \textit{weak nearly K\"ahler} if the covariant derivative of $f$ (or $F$) with respect to the Levi-Civita connection $\nabla^g$
is skew-symmetric:
\begin{align}\label{E-n-K}
(\nabla^g_X f)X=0\quad \Longleftrightarrow \quad (\nabla^g_X F)(X,\,\cdot\,)=0.
\end{align}
If $\nabla^g f=0$, then such $M(f, Q, g)$ is called a \textit{weak K\"ahler manifold}; in this case, $\nabla^g Q=0$.

\begin{example}
\rm
Let $M(f, Q, g)$ be a  weak nearly K\"{a}hler manifold
with a fundamental 2-form $F$, conside\-red as a nonsymmetric Riemannian manifold \((M, G = g + F)\).
Suppose that $\nabla$ is a weighted Einstein's connection
on $M(f, Q, g)$ with totally skew-symmetric torsion.
Let us show that $\nabla$ has a pure torsion,
see \eqref{E-f-torsion}.
Since the manifold is weak nearly K\" ahler, we have \eqref{E-n-K}:
\[
 g\big((\nabla^g_Xf)Y, Z\big) + g\big((\nabla^g_Y f)X, Z\big) = 0.
\]
Polarizing $(\nabla^g_Xf)X=0$ and using the general formula for $\nabla^gF$ under totally skew-symmetric $T$ gives
\[
 \frac{\alpha-2}{4}\,\Delta(Z)+\frac{3\alpha}{4}\,\Delta(fZ)=0
\]
with $\Delta(Z)=T(X,fY,Z)-T(fX,Y,Z)$.
 Since $f$ is non-degenerate and $\alpha\ne0$, the operator
$(\alpha-2)I+3\,\alpha f$ is invertible, since $\langle((\alpha-2)I+3\,\alpha f)X,X\rangle=(\alpha-2)|X|^2$;
hence $\Delta=0$ (for $\alpha\ne2$), i.e. $T$ is pure with respect to $f$ (for $\alpha=2$ it is $6f$, invertible since $f$ is nondegenerate).
\end{example}

The following result generalizes \cite[Theorem~3.5]{rst-63}.

\begin{theorem}\label{mainweak}
Let $M(f, Q, g)$ be a weak almost Hermitian manifold with a fundamental 2-form~\(F\), considered as a nonsymmetric Riemannian manifold \((M, G = g + F)\).
Suppose that a weighted Einstein's connection $\nabla$
has a totally skew-symmetric torsion $(0,3)$-tensor $T$
satisfying the purity condition \eqref{E-f-torsion}.
Then we get the following:
\begin{align}\label{Eq-3.2}
 T(fX,Y,PZ) &=-\frac23\,{\rm d}F(fX,Y,Z)
 {=}\frac12\,g(N_f(X,Y),Z),\ \ P=\alpha I+(\alpha-2)f, \\
\label{nabla_Q0}
\nabla Q &= \nabla^g Q = 0,
\end{align}
and \(M(f, Q, g)\) is a weak nearly K\"ahler manifold.
\end{theorem}

\begin{proof}
Since the purity condition \eqref{E-f-torsion} is true,
the first equality of \eqref{Eq-3.2} follows from \eqref{E-skew-FT}, and the second equality of \eqref{Eq-3.2} follows from \eqref{Eq-2.27b}. Using
\[
 g((\nabla^g_Xf)Y,Z)=\frac\alpha2\,T(X,Y,Z)
 +\frac{\alpha-2}2\,T(X,Y,fZ)
\]
(Theorem~\ref{Pr-2.7}(i)); the extra terms with $T(X,Y,f^2Z)$ cancel:
\begin{align*}
g\big((\nabla^g_X Q)Y, Z\big) &=
-g\big((\nabla^g_X f)fY, Z\big)
+ g\big((\nabla^g_X f)Y, fZ\big) \\
&= \frac\alpha2\big[T(X,Y,fZ)-T(X,fY,Z)  \big]
=0.
\end{align*}
Note that \eqref{E-f-torsion} yields the $Q$-$T$-condition, that is, $T$ is pure with respect to $Q$.
Further, using \eqref{E-skew-gT}, \eqref{E-f-torsion} and $\nabla^g Q=0$, we get $\nabla Q=0$:
\begin{align*}
\notag
 g\big((\nabla_X Q)Y, Z\big)
&=g\big(\nabla_X(QY), Z\big) -g\big(\nabla_X Y, QZ\big) \\
\notag
&= g\big((\nabla^g_X Q)Y, Z\big)
+\frac12\,T(X,QY,Z)-\frac12\,T(X,Y,QZ) = 0.
\end{align*}
By \eqref{Eq-2.27a}, and purity of $T$, we have
$(\nabla^g_X f)X=\frac\alpha2\,T(X,X)+\frac{\alpha-2}2\,T(X,fX)=0$; thus \(M(f, Q, g)\) is a weak nearly K\"ahler~manifold.
\end{proof}

\begin{definition}\label{D-6.3}\rm
Take two (or more) almost Hermitian manifolds $M_j(f_j, g_j)$, thus $f_j^2=-I_{\,j}$. The~pro\-duct $\prod_{\,j=1}^k M_j(\sqrt{\lambda_j}\,f_j, g_j)$ of $k$ weak almost Hermitian manifolds, where $\lambda_j>0$ are different constants, is a weak almost Hermitian manifold with $Q=\bigoplus_{\,j}\lambda_j\,I_{\,j}$. We~call $\prod_{\,j} M_j(\sqrt{\lambda_j}\,f_j, g_j)$ a $(\lambda_1,\ldots,\lambda_k)$-\textit{product of almost Hermitian manifolds} $M_j(f_j, g_j)$.
\end{definition}

The following example represents a set of strictly weak nearly K\"{a}hler manifolds.

\begin{example}
\rm
The $(\lambda_1,\ldots,\lambda_k)$-product of nearly K\"{a}hler manifolds is a weak nearly K\"{a}hler manifold.
A nearly K\"{a}hler manifold of dimension $\le 4$ is a K\"{a}hler manifold, \cite{G-70}.
Some 4-dimensional weak nearly K\"{a}hler ma\-nifolds appear as $(\lambda_1,\lambda_2)$-pro\-ducts of 2-dimensional K\"{a}hler manifolds.
The~6-dimensio\-nal unit sphere in the set of purely imaginary Cayley numbers is an example of a strictly nearly K\"{a}hler manifold.
The classification of weak nearly K\"{a}hler manifolds in dimensions $\ge 4$ is an open problem, see~\cite{rst-63}.
The~$(\lambda_1,\ldots,\lambda_k)$-products of
nearly K\"{a}hler manifolds serve as new models for~NGT.
\end{example}

\begin{lemma}
\label{L-2.4}
Let a nonsymmetric Riemannian manifold $(M,G=g+F)$ be equipped with a
self-adjoint $($with respect to $g)$ endomorphism $Q>0$ such that $[Q,f]=0$ and $f^{2}=-Q$ on $(\ker f)^{\perp}$.
Then at each point $x\in M$ there is an orthonormal basis
 $\big\{e_{1},\lambda_{1}^{-1/2}fe_{1},\ldots,
 e_{m},\lambda_{m}^{-1/2}fe_{m},
 \xi_{1},\ldots,\xi_{s}\big\}$
of $T_{x}M$, called an $f$-$Q$-basis, where $\lambda_{j}>0$ is the eigenvalue of $Q$ on the plane spanned by $e_{j}$ and $fe_{j}$, such that $f$ and $Q$ have block-diagonal structures:
\[
Q=[\lambda_{1}I_{n_{1}},\ldots,\lambda_{k}I_{n_{k}},
\nu_{1},\ldots,\nu_{s}],\qquad
f=[\sqrt{\lambda_{1}}\,J_{n_{1}},\ldots,
\sqrt{\lambda_{k}}\,J_{n_{k}},0_{s}],
\]
where $\lambda_{i}>0$, $\nu_{i}>0$ and $J_{n_{i}}$ is a complex structure $(J_{n_{i}}^{2}=-I_{n_{i}})$ on an $n_{i}$-dimensional subspace of $T_{x}M$.
If $f$ is non-degenerate, then the vectors $\xi_{1},\ldots,\xi_{s}$ are absent.
\end{lemma}

\begin{proof}
Since $[Q,f]=0$, $Q$ preserves $\ker f$; being self-adjoint, it also preserves $(\ker f)^{\perp}$, as does $f$.  On $(\ker f)^{\perp}$ the eigenspaces $D_{i}$ of $Q$, with eigenvalues $\lambda_{i}>0$, are $f$-invariant, and $f^{2}=-\lambda_{i}I$ on $D_{i}$; hence
$J_{n_{i}}:=\lambda_{i}^{-1/2}f|_{D_{i}}$ is a skew-adjoint complex structure on $D_{i}$, and $D_{i}$ has an orthonormal basis of pairs
$\{e,\lambda_{i}^{-1/2}fe\}=\{e,J_{n_{i}}e\}$, in each of which $f$ has the block $\sqrt{\lambda_{i}}\bigl(\begin{smallmatrix}
0&-1\\ 1&0\end{smallmatrix}\bigr)$.
On $\ker f$, $Q$ is self-adjoint and positive definite, so it has an orthonormal eigenbasis
$\{\xi_{1},\ldots,\xi_{s}\}$ with eigenvalues $\nu_{i}>0$, and $f=0$ there.
\end{proof}

The following result generalizes \cite[Theorem~3.9]{rst-63}.

\begin{theorem}\label{Th-001}
Let $M(f, Q, g)$ be a connected weak almost Hermitian manifold with a fundamental 2-form \(F\), considered as a nonsymmetric Riemannian manifold \((M, G = g + F)\).
Suppose that a weighted Einstein's connection $\nabla$ on $M$ with totally skew-symmetric torsion satisfies
\eqref{E-f-torsion}.

{\rm (i)}~If $Q = \lambda\,I$ for $\lambda\in C^\infty(M)$, then $\lambda=const>0$ and
$(\lambda^{-1/2}f,g)$ define a nearly K\"{a}hler structure.

{\rm (ii)}~If $Q\ne\lambda\,I$ for $\lambda\in C^\infty(M)$, then there exist $k>1$ mutually orthogonal even-dimensional distributions
${\mathcal D}_i\subset TM\ (1\le i\le k)$ such that $\bigoplus_{\,i}{\mathcal D}_i=TM$ and ${\mathcal D}_i$ are the eigen-distributions of $Q$ with distinct constant eigenvalues $\lambda_i:$  $0<\lambda_1<\ldots<\lambda_k$; moreover, each ${\mathcal D}_i$ defines a $\nabla^g$-totally geodesic foliation and $M(f,Q,g)$ locally splits as a $(\lambda_1,\ldots,\lambda_k)$-product of nearly K\"{a}hler manifolds.
\end{theorem}

\begin{proof}

(i) By \eqref{nabla_Q0}, we get $\lambda=const>0$, hence
$(\lambda^{-1/2}f,g)$ is an almost Hermitian structure.
Since the purity condition \eqref{E-f-torsion} is true, by Theorem~\ref{mainweak}, $(\lambda^{-1/2}f,g)$ define a nearly K\"{a}hler structure.

(ii) Since $Q=-f^2$ is not conformal, it has $k>1$ different eigenvalues $0<\lambda_1<\ldots<\lambda_k$ of even multiplicities $n_1,\ldots,n_k$.
By Lemma~\ref{L-2.4}  (where $s=0$), there exists an $f$-$Q$-{basis} at a point $x\in M$, in which $f$ and $Q$ have block-diagonal structures:
$Q = [\lambda_1I_{\,n_1},\ldots,\lambda_kI_{\,n_k}]$ and $f=[\sqrt{\lambda_1}J_{\,n_1},\ldots,\sqrt{\lambda_k}J_{\,n_k}]$, where $J_{\,n_i}$ is a complex structure on a $n_i$-dimensional subspace of~$T_xM$.

Since $Q$ is $\nabla^g$-parallel, see \eqref{nabla_Q0}, we get the same structure at every point of $M$, that is, $k$ and all $\lambda_i$ are constant on $M$, and
there exist mutually orthogonal $\nabla^g$-parallel (and $f$-invariant) eigen-distributions ${\mathcal D}_i$ of $Q$ with constant different eigenvalues $\lambda_i$.
Using the purity condition \eqref{E-f-torsion} for any vector fields $X,Y\in{\mathcal D}_i$, i.e., $QX=\lambda_iX$ and $QY=\lambda_iY$, we have
\begin{align*}
 Q[X,Y] = Q\{\nabla^g_XY-\nabla^g_YX\} = \nabla^g_X(QY)-\nabla^g_Y(QX)  =\lambda_i\{\nabla^g_XY-\nabla^g_YX\} =\lambda_i[X,Y].
\end{align*}
Hence each ${\mathcal D}_i$ is involutive
and defines a foliation ${\mathcal F}_i$.
Similarly we can show that $Q(\nabla^g_XY)=\nabla^g_X(QY)=\lambda_i\nabla^g_XY$,
hence ${\mathcal F}_i$ is a $\nabla^g$-totally geodesic foliation, and by de Rham Decomposition Theorem (see \cite{KN}), our manifold locally splits as the
$(\lambda_1,\ldots,\lambda_k)$-product of almost Hermitian manifolds. By Theorem~\ref{mainweak}, the factors are
nearly K\"{a}hler~manifolds.
\end{proof}

\begin{example}\label{ex:product-nk}
\rm
Let $(M_j,f_j,g_j)$, $1\le j\le k$, be $k\ge2$ nearly K\"ahler manifolds with fundamental $2$-forms $F_j$, let $\lambda_j>0$ be distinct constants, and let $M=\prod_{j=1}^k M_j$ with the product metric $g=\bigoplus_j g_j$~and
\begin{align*}
 f=\bigoplus\nolimits_{j=1}^k \sqrt{\lambda_j}\,f_j,\qquad
 Q=-f^2=\bigoplus\nolimits_{j=1}^k \lambda_j I_j,\qquad
 F(X,Y)=g(X,fY) =\bigoplus\nolimits_{j=1}^k\sqrt{\lambda_j}\,F_j .
\end{align*}
Thus $M(f,Q,g)$ is the $(\lambda_1,\ldots,\lambda_k)$-product of Definition~\ref{D-6.3}; it is weak nearly K\"ahler, since
\[
 (\nabla^g_Xf)X=\sqrt{\lambda_j}(\nabla^{g_j}_Xf_j)X=0\qquad (X\in TM_j),
\]
and $\nabla^gQ=0$. Moreover,
$(\nabla^g_XF)(Y,Z)$ is totally skew-symmetric, thus
$(\nabla^g_XF)(Y,Z)=\frac13\,{\rm d}F(X,Y,Z)$ by \eqref{E-3.3}, and ${\rm d}F$ is pure with respect to $f$: indeed, ${\rm d}F|_{M_j} =\sqrt{\lambda_j}\,{\rm d}F_j$ is pure with respect to $f_j$, hence with respect to $\sqrt{\lambda_j}f_j$, and ${\rm d}F$ vanishes on mixed triples.

Fix $\alpha\ne0$ and put $P=\alpha I+(\alpha-2)f$.
On $M_j$, $P_j=\alpha I+(\alpha-2)\sqrt{\lambda_j}f_j$ is invertible, so there is a unique $(0,3)$-tensor $T_j$ on $M_j$ with
\begin{equation}\label{ex:T-def}
T_j(X,Y,P_jZ)=-\frac23\,{\rm d}F(X,Y,Z)\qquad
(X,Y,Z\in TM_j),
\end{equation}
namely, writing
${\rm d}F_j^{\,f}(X,Y,Z)={\rm d}F_j(X,Y,f_jZ)$,
\[
T_j=-\frac{2}{3\bigl(\alpha^2+(\alpha-2)^2\lambda_j\bigr)}
\Bigl[\alpha\sqrt{\lambda_j}\,{\rm d}F_j
-(\alpha-2)\lambda_j\,{\rm d}F_j^{\,f}\Bigr].
\]
Since ${\rm d}F_j$ and ${\rm d}F_j^{\,f}$ are 3-forms pure with respect to $f_j$, $T_j$ is totally skew-symmetric and pure with respect to $\sqrt{\lambda_j}f_j$.  Note that $T_j$ depends on $\lambda_j$ and $\alpha$: the torsion is not invariant under $f_j\mapsto\sqrt{\lambda_j}f_j$, and already for $\alpha=2$ one gets
$T_j=-\frac13\,\sqrt{\lambda_j}\,{\rm d}F_j$, i.e.\ $\sqrt{\lambda_j}$ times the torsion $-\frac13\,{\rm d}F_j$ of the Einstein connection of $(M_j,f_j,g_j)$.
Define $T=\bigoplus_j T_j$ (so $T$ vanishes on mixed triples) and
\[
\nabla_XY=\nabla^g_XY+\tfrac12\,T(X,Y).
\]
Then $\nabla g=0$, the torsion $T$ of $\nabla$ is totally
skew-symmetric, and $T$ is pure with respect to $f$, since $f$ preserves each factor and $T$ vanishes on mixed triples.  We check \eqref{metein0-b}.
With $K(X,Y)=\frac12\,T(X,Y)$,
\begin{align*}
(\nabla_X\,F)(Y,Z)&=(\nabla^g_X\,F)(Y,Z)-K(X,Y,fZ)+K(X,Z,fY) \\
&=\frac13\,{\rm d}F(X,Y,Z)-T(X,Y,fZ),
\end{align*}
using purity and total skew-symmetry of $T$ in the last step.  By \eqref{ex:T-def}, we obtain
$\alpha T(X,Y,Z)+(\alpha-2)T(X,Y,fZ)=
-\frac23\,{\rm d}F(X,Y,Z)$ on each factor,
and both sides vanish on mixed triples; hence
\[
(\nabla_XF)(Y,Z)=-\frac\alpha2\bigl[T(X,Y,Z)+T(X,Y,fZ)\bigr]
=-\frac\alpha2\,G(T(X,Y),Z),
\]
which together with $\nabla g=0$ is \eqref{metein0-b}.  Thus $\nabla$ is a weighted Einstein connection with weight $\alpha$, totally skew-symmetric torsion satisfying the purity condition \eqref{E-f-torsion}, and $\nabla Q=0$ by \eqref{nabla_Q0}. By~Theorem~\ref{Pr-2.7}(i),
\[
(\nabla^g_Xf)Y=\frac\alpha2\,T(X,Y)
+\frac{\alpha-2}2\,T(X,fY);
\]
in particular, for $\alpha=2$, $T(X,Y)=(\nabla^g_Xf)Y$ as a
vector-valued tensor, while $T=-\nabla^gF$ as (0,3)-tensors.
The connection $\nabla$ is the unique weighted Einstein connection on $(M,G=g+F)$ with totally skew-symmetric torsion satisfying \eqref{E-f-torsion}:
by Theorem~\ref{Pr-2.7} any such connection satisfies \eqref{ex:T-def} and $\nabla=\nabla^g+\frac12\,T$, and $P$ is invertible. It is not the direct sum of the Einstein connections of the factors $(M_j,f_j,g_j)$ unless $\lambda_j=1$ for all $j$; on mixed pairs $\nabla_XY=\nabla^g_XY$.
\end{example}

\section{Weak almost contact metric manifolds}
\label{sec:w.a.c.m}

In this section, we consider a weak a.c.m. manifold
as a nonsymmetric Riemannian manifold \((M, G = g + F)\)
with $\dim\ker F=1$, equipped with a weighted Einstein's connection $\nabla$ with totally skew-symmetric torsion,
and assume that the torsion $T$ is pure with respect to $f$, that is, \eqref{E-f-torsion} is true.

A \textit{weak a.c.m. structure}, see \cite{rov-137},
on a connected differentiable manifold $M^{2n+1}$ is a set $(f,Q,\xi$, $\eta,g)$, where $g$ is a  Riemannian metric on $M$, $f$ is a (1,1)-tensor (which is different from the tensor $f$ for a weak almost Hermitian structure) such that the distribution $\ker\eta$ is $f$-invariant, that is, $f(\ker\eta)\subset\ker\eta$,
$\xi$~is a unit vector field,
$\eta$ is a 1-form such that ${\eta}({\xi})=1$, satisfying
\begin{align}\label{2.2}
 g({f} X,{f} Y)= g(X,Q\,Y) -{\eta}(X)\,{\eta}(Y),
\end{align}
where $Q:=-{f}^2 + \eta\otimes\xi$ is the non-degenerate (1,1)-tensor (which differs from the tensor $Q$ for a weak almost Hermitian structure).
Therefore, $\ker f=\{\xi\}$ and ${\rm Im}\,f=\ker\eta$.
 Note that $Q=I$
for a.c.m. manifolds.
A \textit{weak contact met\-ric structure} is a weak a.c.m. structure satisfying
\[
 {\rm d}\eta(X,Y)=g(X,fY).
\]
For a weak a.c.m. structure with $g>0$ the self-adjoint
tensor $Q$ is positive definite, and we have
\begin{eqnarray*}
 {f}\,\xi=0,\quad
 \eta\circ{f}=0,\quad
 [Q,\,{f}]=0,\quad
 Q\,\xi=\xi,\quad
 \eta\circ Q=\eta.
\end{eqnarray*}
For a weak contact metric structure, $\xi$ is a geodesic vector field, that is, $\nabla^g_\xi\,\xi=0$.

\begin{example}\label{Ex-7.1}\rm
Let $(M,f,\xi,\eta,g)$ be an a.c.m. (or, contact metric) manifold. Set
\begin{eqnarray}\label{E-cont-lambda}
 f' = \lambda\,f,\qquad
 Q= \lambda^2 I + (1-\lambda^2)\,\eta\otimes\xi ,
 \qquad
 g' = \lambda^{-1}\,g+(1-\lambda^{-1})\,\eta \otimes\eta,
\end{eqnarray}
where $\lambda>0$ is a differentiable function.
Then $(f',Q,\xi,\eta,g')$ is a weak a.c.m. (or, weak contact metric) structure, e.g., \cite[Theorem~30]{rov-137}.
This construction shows that some weak a.c.m. manifolds naturally arise from classical ones
by the deformation~\eqref{E-cont-lambda}.
\end{example}

\begin{example}
\rm
Take an almost Hermitian manifold $(\bar M^{2n},J,\bar g)$, where $J^2=-{I}$ and a real line $(\mathbb{R}, dt^2)$.
Consider the Riemannian product
$(M,g)=\bigl(\bar M\times\mathbb{R},\; \bar g\oplus dt^2\bigr)$. Then $(M,f,Q,\xi,\eta,g)$ is a weak a.c.m. manifold, with $\xi=\partial_t$, $\eta=dt$,
$f=\sqrt{\lambda}\,J$ and $f^2=-\lambda\,I$ on $\ker\eta$, and $Q=\lambda I + (1-\lambda)\,\eta\otimes\xi$, where $\lambda\in\mathbb{R}_+$.
On $T\bar M$ we~get $Q=\lambda I$.
The 2-form $F$ corresponding to $f$ is given on $T\bar M$ by $F(X,Y)=g(X,\sqrt\lambda J Y)$.
Hence, $(\nabla^g_XF)(Y,Z)=0$, whenever $X$ belongs to one factor and at least one of $Y,Z$ belongs to the second factor.
\end{example}

\begin{proposition}
Let $M(f, Q, \xi, \eta, g)$ be a weak a.c.m. manifold considered as a nonsymmetric Riemannian manifold \((M, G = g + F)\), and $\nabla$ a weighted Einstein's connection
with totally skew-symmetric torsion. Then
${\rm d}\eta(X,\xi)=0$ and $\nabla^g_\xi\,\xi=0$ hold,
i.e.,  $\xi$ is a geodesic vector field.
\end{proposition}

\begin{proof}
Putting $X=Y=\xi$ in \eqref{2.7^*} and using $f\xi=0$ and the total skew-symmetry of $T$, every term on the right-hand side vanishes; hence $(\nabla^g_\xi F)(\xi,Z)=0$ for all $Z$. By \eqref{2.2} and \eqref{important},
\[
g(\nabla^g_\xi\xi,QZ)=-g\bigl((\nabla^g_\xi f)\xi,fZ\bigr)
=(\nabla^g_\xi F)(\xi,fZ)=0\quad\forall\,Z,
\]
and $Q$ is non-degenerate, so $\nabla^g_\xi\,\xi=0$.  Finally, $\mathrm {\rm d}\eta(X,\xi)=g(\nabla^g_X\,\xi,\xi)-g(\nabla^g_\xi\,\xi,X)=0$, since $g(\nabla^g_X\xi,\xi)=0$.
\end{proof}

A weak a.c.m. manifold is called
\textit{normal} if the following tensor vanishes:
\begin{equation*}
 N^{(1)} = N_f + 2\,{\rm d}\eta \otimes \xi .
\end{equation*}

\begin{proposition}
[see {\cite[Proposition~7]{rov-137}}]
For a weak a.c.m.\ structure
we get
\begin{equation}\label{MAINW}
\begin{aligned}
 2\,g\big((\nabla^g_Xf)Y,Z\big)
 ={}&\mathrm dF(X,fY,fZ)-\mathrm dF(X,Y,Z)
 +g\big(N^{(1)}(Y,Z),fX\big) \\
 &+\big({\rm d}\eta(fY,Z)-{\rm d}\eta(fZ,Y)\big)\eta(X) +{\rm d}\eta(fY,X)\eta(Z) \\
&-{\rm d}\eta(fZ,X)\eta(Y) +N^{(5)}(X,Y,Z).
\end{aligned}
\end{equation}
where the skew-symmetric with respect to $Y$ and $Z$ tensor
$N^{(5)}(X,Y,Z)$ is defined by
\begin{align*}
& N^{(5)}(X,Y,Z)= fZ\bigl(g(X,\widetilde QY)\bigr)
-fY\bigl(g(X,\widetilde QZ)\bigr)+g([X,fZ],\widetilde QY)\\
&-g([X,fY],\widetilde QZ) +g\bigl([Y,fZ]-[Z,fY]-f[Y,Z],\widetilde QX\bigr)
-X\bigl(g(\widetilde QY,fZ)\bigr),
\end{align*}
using the tensor $\widetilde Q=Q-I$.  For particular values of the
tensor $N^{(5)}$ we get
\begin{align*}
N^{(5)}(X,\xi,Z)&=g([\xi,fZ]-f[\xi,Z],\widetilde QX)
=g((\mathcal L_\xi f)Z,\widetilde QX),\\
N^{(5)}(\xi,Y,Z)&=g([\xi,fZ],\widetilde QY)
-g([\xi,fY],\widetilde QZ)-\xi\bigl(g(\widetilde QY,fZ)\bigr),\\
N^{(5)}(\xi,\xi,Z)&=0.
\end{align*}
\end{proposition}


\begin{theorem}\label{T-3.18}
Let $M(f,Q,\xi,\eta,g)$ be a connected weak a.c.m.\ manifold and $\nabla$ a
weighted Einstein connection with totally skew-symmetric torsion $T$ satisfying the purity condition \eqref{E-f-torsion}. Then
\begin{enumerate}
\item[\rm (i)] $\nabla^g\xi=0$ and $\mathrm {\rm d}\eta=0$; in particular $\ker\eta$ is involutive and $M$ locally splits along $\{\xi\}$ and $\ker\eta$;
\item[\rm (ii)] $g(N^{(1)}(X,Y),Z)=-\frac43\,\mathrm dF(X,Y,fZ)$ is
totally skew-symmetric and $N^{(1)}(X,Y)\perp\xi$;
\item[\rm (iii)] $N^{(5)}$ is totally skew-symmetric and
\begin{equation*}
N^{(5)}(X,Y,Z)=-\frac13\,\mathrm dF(X,Y,\widetilde QZ),
\qquad \widetilde Q=Q-I;
\end{equation*}
\item[\rm (iv)] $\nabla^gQ=\nabla Q=0$;
hence, $Q$ has constant eigenvalues and their multiplicities on $M$;
\item[\rm (v)] there exist $k\ge1$ mutually orthogonal even-dimensional distributions
${\mathcal D}_i\subset\ker\eta$ such that $\bigoplus_{\,i=1}^k{\mathcal D}_i=\ker\eta$ and ${\mathcal D}_i$ are eigen-distributions of $Q$ with constant eigenvalues 
$0<\lambda_1<\ldots<\lambda_k$;
moreover, the distributions ${\mathcal D}_i$ are involutive and define $\nabla^g$-totally geodesic foliations, and $M(f,Q,\xi,\eta, g)$ is locally a $(1,\lambda_1,\ldots,\lambda_k)$-product of a real line and $k$ nearly K\"{a}hler manifolds.
\end{enumerate}
\end{theorem}

\begin{proof}
By Theorem~\ref{Pr-2.7}, $\nabla g=0$ and $(\nabla^g_XF)(Y,Z)=\frac13\mathrm dF(X,Y,Z)$, that is,
$g((\nabla^g_Xf)Y,Z)=-\frac13\mathrm dF(X,Y,Z)$, and $\mathrm dF$
is pure with respect to $f$.  Since $f\xi=0$ and
$\ker\eta=\operatorname{Im}f$, purity gives
$\mathrm dF(\xi,\cdot,\cdot)=0$ and $T(\xi,\cdot,\cdot)=0$.

(i) Putting $Y=\xi$ above gives $(\nabla^g_Xf)\xi=0$, i.e.\
$f\nabla^g_X\xi=0$.  Hence $\nabla^g_X\xi\in\ker f
=\operatorname{span}\{\xi\}$; being orthogonal to $\xi$, it
vanishes.  Thus $\nabla^g\xi=0$, $\mathrm {\rm d}\eta=0$, and the local
splitting follows from the de Rham decomposition theorem.
(ii) By (i), $N^{(1)}=N_f$, and the formula is Theorem~\ref{Pr-2.7}(ii).

For (iii) and (iv) note the identity, for $\omega=\mathrm dF$ (the purity of $\mathrm dF$) or $\omega=T$,
\begin{equation*}
\omega(\widetilde QX,Y,Z)=\omega(X,\widetilde QY,Z)
=\omega(X,Y,\widetilde QZ),
\end{equation*}
which follows from $\widetilde Q=-f^2-I+\eta\otimes\xi$,
$\omega(\xi,\cdot,\cdot)=0$ and purity of $\omega$:
$\omega(f^2X,Y,Z)=\omega(fX,fY,Z)=\omega(X,f^2Y,Z)$, etc.
In particular, $S(X,Y,Z):=\mathrm dF(X,Y,\widetilde QZ)$ is
totally skew-symmetric: $S(Y,X,Z)=-S(X,Y,Z)$ is clear, and
$S(X,Z,Y)=\mathrm dF(X,Z,\widetilde QY)
=\mathrm dF(\widetilde QX,Z,Y)=-S(X,Y,Z)$.

(iii) Insert $\mathrm {\rm d}\eta=0$,
\begin{align*}
 g((\nabla^g_Xf)Y,Z)&=-\frac13\mathrm dF(X,Y,Z),\\
 \mathrm dF(X,fY,fZ)&=\mathrm dF(X,Y,f^2Z)
=-\mathrm dF(X,Y,QZ)
\end{align*}
and, by (ii),
$g(N^{(1)}(Y,Z),fX)=-\frac43\mathrm dF(Y,Z,f^2X)
=\frac43\mathrm dF(X,Y,QZ)$
into
\eqref{MAINW}.  This gives
\[
-\frac23\mathrm dF(X,Y,Z)
=-\mathrm dF(X,Y,Z)+\frac13\mathrm dF(X,Y,QZ)+N^{(5)}(X,Y,Z),
\]
hence $N^{(5)}(X,Y,Z)=-\frac13\,{\mathrm d}F(X,Y,\widetilde QZ)$, totally skew-symmetric by the remark above.  Note that the right-hand side is independent of $\alpha$ and vanishes for $Q=I$.

(iv) From $Q=-f^2+\eta\otimes\xi$ and $\nabla^g\xi=0$,
\[
g\big((\nabla^g_XQ)Y,Z\big)
=\frac13\big[\mathrm dF(X,fY,Z)-\mathrm dF(X,Y,fZ)\big]=0
\]
by purity of $\mathrm dF$.  Moreover,
$\nabla_XY=\nabla^g_XY+\frac12T(X,Y)$ by Theorem~\ref{Pr-2.7}, so
\[
g\big((\nabla_XQ)Y,Z\big)
=\frac12\big[T(X,QY,Z)-T(X,Y,QZ)\big]=0
\]
by the identity above applied to $\omega=T$.  Thus
$\nabla^gQ=\nabla Q=0$.

(v) By (iv), $Q|_{\,\ker\eta}$ has $k\ge1$ distinct eigenvalues $\lambda_i>0$ of even multiplicities $n_i$, and $\sum\nolimits_{\,i=1}^k n_i=2n$.
By Lemma~\ref{L-2.4} (where $s=1$ and $\nu_1=1$), there exists an $f$-$Q$-{basis} of $T_x M$, in which $f$ and $Q$ restricted on $\ker\eta_x$ have block-diagonal forms:
$f|_{\ker\eta}= [\sqrt{\lambda_1}J_{n_1},\ldots,\sqrt{\lambda_k}J_{n_k}]$
and $Q|_{\ker\eta} = [\lambda_1I_{n_1},\ldots,\lambda_kI_{n_k}]$,
where $J_{n_i}$ is a complex structure on a $n_i$-dimensional subspace of~$\ker\eta_x$.
Since $Q$ is $\nabla^g$-parallel, we get the same structure at each point of $M$, i.e., $k$ and all $\lambda_i$ are constant on $M$, and there exist mutually orthogonal $\nabla^g$-parallel   (and $f$-invariant)
eigen-distributions ${\mathcal D}_i\subset\ker\eta$ of $Q$ with constant different eigenvalues $\lambda_i$.
The rest of the proof is similar to the proof of Theorem~\ref{Th-001}.
\end{proof}


\begin{example}\label{ex:product-acm}\rm
Let $(M_j,f_j,g_j)$, $1\le j\le k$, and $\lambda_j>0$ be as in Example~\ref{ex:product-nk}, and let $M=\mathbb R\times\prod_{j=1}^kM_j$ with
\begin{align*}
 g={\rm d}t^2\oplus\bigoplus\nolimits_{j=1}^k g_j,\ \
\xi=\partial_t,\ \ \eta=dt,\quad
f=0\oplus\bigoplus\nolimits_{j=1}^k\!\sqrt{\lambda_j}\,f_j,\quad
Q=-f^2+\eta\otimes\xi =1\oplus\bigoplus\nolimits_{j=1}^k\lambda_j I_j .
\end{align*}
Then $(f,Q,\xi,\eta,g)$ is a weak a.c.m.\ structure, the
$(1,\lambda_1,\ldots,\lambda_k)$-product of a real line and $k$ nearly K\"ahler manifolds; ${\rm d}\eta=0$, $\nabla^g\xi=0$, $\nabla^gQ=0$, $(\nabla^g_Xf)X=0$, and ${\rm d}F$ is pure with respect to $f$ and vanishes
whenever one of its arguments is $\xi$.

Fix $\alpha\ne0$, put $P=\alpha I+(\alpha-2)f$, and define $T$ by $T=\bigoplus_jT_j$ on $\ker\eta=\bigoplus_jTM_j$, with $T_j$ as in \eqref{ex:T-def}, and $T(\xi,\cdot,\cdot)=0$. Since $P\xi=\alpha\,\xi$ and ${\rm d}F(\xi,\cdot,\cdot)=0$, the identity
$T(X,Y,PZ)=-\frac23\,{\rm d}F(X,Y,Z)$ holds for $X,Y,Z\in TM$, including the $\xi$-direction.
As in Example~\ref{ex:product-nk}, $T$ is totally skew-symmetric and pure w.r.t. $f$ (using $f\xi=0$ and $T(\xi,\cdot,\cdot)=0$), and
$\nabla=\nabla^g+\frac12T$ satisfies $\nabla g=0$, $\nabla\xi=0$ and
\[
 (\nabla_XF)(Y,Z)=\tfrac13dF(X,Y,Z)-T(X,Y,fZ)
 =-\tfrac\alpha2\,G(T(X,Y),Z),
\]
so $\nabla$ is a weighted Einstein connection with weight $\alpha$, totally skew-symmetric torsion satisfying \eqref{E-f-torsion}.  Moreover, $\nabla Q=0$: indeed $\nabla^gQ=0$ and $T(X,\cdot)$ commutes with $Q$, since $T$ preserves each factor $TM_j$ and annihilates $\xi$, while $Q$ is a constant multiple of the identity on each of these subspaces. By Theorem~\ref{Pr-2.7}(i),
$(\nabla^g_X\,f)Y=\frac\alpha2\,T(X,Y)
+\frac{\alpha-2}2\,T(X,fY)$; for $\alpha=2$,
$T(X,Y)=(\nabla^g_X\,f)Y$ and $T=-\nabla^g\,F$ as (0,3)-tensors. Uniqueness among weighted Einstein connections with totally skew-symmetric torsion satisfying
\eqref{E-f-torsion} follows from Theorem~\ref{Pr-2.7} as in Example~\ref{ex:product-nk}, $P$ being invertible.
\end{example}

\section{Weak metric $f$-manifolds}
\label{sec:weak-f}

In this section, we consider a weak metric $f$-manifold as a nonsymmetric Riemannian manifold $(M,G=g+F)$ with $\dim\ker F=const\ge1$, equipped with a weighted Einstein connection $\nabla$ with totally skew-symmetric torsion,
and assume that the torsion $T$ is pure with respect to $f$, that is, \eqref{E-f-torsion} is true. This extends Section~\ref{sec:w.a.c.m}, which corresponds to $s=1$, to several characteristic vector fields; see
the survey \cite{rst-149} for the geometry of weak metric $f$-manifolds and their distinguished classes.

\begin{definition}
\rm
A \textit{weak metric $f$-structure} on a smooth manifold $M^{2n+s}$ consists of $(f,Q,\vec\xi,\vec\eta,g)$, where $g$ is a Riemannian metric, $f$ is a skew-symmetric
(1,1)-tensor of rank $2n$, $\vec\xi=(\xi_1,\ldots,\xi_s)$ are orthonormal vector fields satisfying $f\xi_i=0$, $\vec\eta=(\eta^1,\ldots,\eta^s)$,
$\eta^i=g(\xi_i, \cdot)$ for $1 \le i \le s$, are the dual $1$-forms, $\eta^i|_{\mathcal D}=0$, where
${\mathcal D}=f(TM)$, and
 $Q:=-f^2+\sum\nolimits_{\,i}\eta^i\otimes\xi_i$.
Consequently,
\begin{align}\label{2.2f}
 g(fX,fY)=g(X,QY)-\sum\nolimits_{\,i}\eta^i(X)\,\eta^i(Y)
 \qquad (X,Y\in\mathfrak{X}_M).
\end{align}
The tensor $Q$ is self-adjoint and positive definite; it measures the deviation
from a metric $f$-structure (where $Q=I$), and $f^3+fQ=0$.
A weak metric $f$-structure is called \textit{normal} if
\[
 \mathcal{N}^{(1)}:=N_f+2\sum\nolimits_{\,i}{\rm d}\eta^i\otimes\xi_i=0,
\]
where $N_f(X,Y)=f^2[X,Y]+[fX,fY]-f[fX,Y]-f[X,fY]$ is the Nijenhuis torsion of $f$.
\end{definition}

Following \cite{rst-149}, a weak metric $f$-structure is called \emph{weak almost $K$} if ${\rm d}F=0$,
\emph{weak almost $C$} if $F$ and all $\eta^i$ are closed,
and \emph{weak almost $\mathcal S$} if
$F={\rm d}\eta^1=\dots=d\eta^s$ (hence ${\rm d}F=0$), where $F(X,Y):=g(X,fY)$;
if, in addition, it is normal, then
it is called \emph{weak $K$}, \emph{weak $C$}, and \emph{weak~$\mathcal S$},~respectively.

A weak metric $f$-structure is a~special case of an 
almost pro\-duct structure, defined by complementary orthogonal distributions $f(TM)$ and $\ker f$.
Foliations appear when one or both distributions are involutive. A~distribution is said to be {totally geodesic} if its second fundamental form va\-nishes, that is, {any geodesic of $M$ that is tangent to the distribution at one point is tangent to the distribution at all its points}.
An involutive and totally geodesic distribution defines a totally geodesic~foliation.

For $Q=I$ one recovers the classical metric $f$-structures; for $s=1$, the weak a.c.m.\ structures of Section~\ref{sec:w.a.c.m}.
Note that $F(\xi_i,\cdot)=0$ and $F|_{\mathcal D}$ is non-degenerate. Pointwise, Lemma~\ref{L-2.4} applies with the present $s$ and with $\nu_i=1$ on
$\ker f=\operatorname{span}\{\xi_1,\dots,\xi_s\}$, since $Q\xi_i=\xi_i$: at each $x\in M$ there is an $f$-$Q$-basis of $T_xM$ in which
\[
Q=[\lambda_1I_{n_1},\dots,\lambda_kI_{n_k},1,\dots,1],\qquad
f=[\sqrt{\lambda_1}J_{n_1},\dots,\sqrt{\lambda_k}J_{n_k},0_s],
\]
where $\lambda_j>0$ are the distinct eigenvalues of $Q|_{\mathcal D_x}$ of even multiplicities $n_j$ and $J_{n_j}$ is a complex structure on the corresponding eigenspace. In particular, the eigenvalues of $Q$ on
$\ker f$ are all equal to 1; the freedom in Lemma~\ref{L-2.4}, $\nu_i>0$, does not occur for weak metric $f$-structures.

\begin{example}
Let $(M,f,\vec\xi,\vec\eta,g)$ be a classical metric $f$-manifold. Set
\[
f'=\lambda f,\quad
Q=\lambda^2 I+(1-\lambda^2)\sum\nolimits_i\eta^i\otimes\xi_i,\quad
g'=\lambda^{-1}g+(1-\lambda^{-1})\sum\nolimits_i\eta^i\otimes\eta^i,
\]
where $\lambda>0$ is a differentiable function. Then
$(f',Q,\vec\xi,\vec\eta,g')$ is a weak metric $f$-structure, cf.\ Example~\ref{Ex-7.1}. This construction shows that some weak metric $f$-manifolds naturally arise from classical ones by deformation.
\end{example}

\begin{example}
\rm
Take an almost Hermitian manifold $(\bar M^{2n},J,\bar g)$, $J^2=-I$, and Euclidean space $(\mathbb R^s,{\rm d}t_1^2+\dots+{\rm d}t_s^2)$. On the Riemannian product $(M,g)=\bar M\times\mathbb R^s$ put $\xi_i=\partial_{t_i}$,
$\eta^i={\rm d}t_i$, $f=\sqrt\lambda\,J$ on $T\bar M$, $f\xi_i=0$, and $Q=\lambda I
+(1-\lambda)\sum_i\eta^i\otimes\xi_i$, where $\lambda>0$ is a constant. Then $(f,Q,\vec\xi,\vec\eta,g)$ is a weak metric $f$-structure with $Q|_{\mathcal D}=\lambda I$, $\mathcal D=T\bar M$, and $F(X,Y)=g(X,\sqrt\lambda JY)$ on $\mathcal D$.
\end{example}

\begin{proposition}\label{prop:f-geodesic}
Let $M(f,Q,\vec\xi,\vec\eta,g)$ be a weak metric $f$-manifold considered as a nonsymmetric Riemannian manifold $(M,G=g+F)$, and $\nabla$ a weighted Einstein connection with totally skew-symmetric torsion. Then
$\nabla^g_{\xi_i}\xi_j=0$ for all $i,j$; in particular
$[\xi_i,\xi_j]\in\ker f$ is orthogonal to $\mathcal D$, and
${\rm d}\eta^i(X,\xi_j)=g(\nabla^g_X\xi_i,\xi_j)$.
\end{proposition}

\begin{proof}
Putting $X=\xi_i$, $Y=\xi_j$ in \eqref{2.7^*} and using $f\xi_i=0$ and the total skew-symmetry of $T$, every term on the right-hand side vanishes; hence
$(\nabla^g_{\xi_i}F)(\xi_j,Z)=0$ for all $Z$.
By \eqref{2.2f} and \eqref{important},
\[
g(\nabla^g_{\xi_i}\xi_j,QZ)
=-g\big((\nabla^g_{\xi_i}f)\xi_j,fZ\big)
=(\nabla^g_{\xi_i}F)(\xi_j,fZ)=0\qquad\forall\,Z,
\]
and $Q$ is non-degenerate, so $\nabla^g_{\xi_i}\xi_j=0$. The formula for ${\rm d}\eta^i(X,\xi_j)$ follows from
${\rm d}\eta^i(X,\xi_j)=g(\nabla^g_X\xi_i,\xi_j)-g(\nabla^g_{\xi_j}\xi_i,X)$.
Note that for $s>1$ this does not give ${\rm d}\eta^i=0$ without purity; see Theorem~\ref{thm:weak-f}~(i) and the remark after~it.
\end{proof}

\begin{proposition}[see {\cite[Proposition~2]{rst-149}}]
For a weak metric $f$-structure $(f,Q,\vec\xi,\vec\eta,g)$, we get
\begin{align}\label{eq:f-nabla-f}
\nonumber
 2\,g\big((\nabla^g_Xf)Y,Z\big) =&\,
 \sum\nolimits_i\big\{\big[{\rm d}\eta^i(fY,Z){-}{\rm d}\eta^i(fZ,Y)\big]\eta^i(X)
{+}{\rm d}\eta^i(fY,X)\eta^i(Z) -{\rm d}\eta^i(fZ,X)\eta^i(Y)\big\}\\
&+{\rm d}F(X,fY,fZ)-{\rm d}F(X,Y,Z)+g\big(N^{(1)}(Y,Z),fX\big) +N^{(5)}(X,Y,Z),
\end{align}
where the skew-symmetric with respect to $Y$ and $Z$ tensor
$N^{(5)}(X,Y,Z)$ is defined by
\begin{align*}
& N^{(5)}(X,Y,Z)
=fZ\big(g(X,\widetilde QY)\big)-fY\big(g(X,\widetilde QZ)\big)+g\big([X,fZ],\widetilde QY\big)\\
&-g\big([X,fY],\widetilde QZ\big) +g\big([Y,fZ]-[Z,fY]-f[Y,Z],\widetilde QX\big)
-X\big(g(\widetilde QY,fZ)\big),
\end{align*}
using the tensor $\widetilde Q=Q-I$. For particular values of the tensor
$N^{(5)}$ we get
\[
N^{(5)}(X,\xi_i,Z)=g\big((\mathcal L_{\xi_i}f)Z,\widetilde QX\big),\qquad
N^{(5)}(\xi_i,\xi_j,Z)=0 .
\]
\end{proposition}

Note that \eqref{eq:f-nabla-f} is \eqref{MAINW} for $s=1$, and that the definition of $N^{(5)}$ above
is the tensorial one used in Section~\ref{sec:w.a.c.m};
it vanishes for $Q=I$, i.e.\ for classical metric $f$-structures.

\begin{theorem}\label{thm:weak-f}
Let $M(f,Q,\vec\xi,\vec\eta,g)$ be a connected weak metric $f$-manifold and $\nabla$ a weighted Einstein connection with totally skew-symmetric torsion $T$ satisfying the purity condition \eqref{E-f-torsion}. Then
\begin{enumerate}
\item[\rm (i)] $\nabla^g_X\xi_i\in\ker f$ for all $X$ and $i$; hence the distributions $\ker f$ and $\mathcal D$ are $\nabla^g$-parallel and involutive, and $M$ locally splits as a product of $\mathbb R^s$ and a $2n$-dimensional manifold tangent to $\mathcal D$. Locally one can
choose a $\nabla^g$-parallel orthonormal frame of $\ker f$; for the given frame, $\nabla^g\xi_i=0$ and
${\rm d}\eta^i=0$ hold if, e.g., ${\rm d}\eta^i=0$ is assumed in addition (in particular for weak almost $C$ structures);
\item[\rm (ii)] $g(N_f(X,Y),Z){=}-\frac43\,{\rm d}F(X,Y,fZ)$ is totally skew-symmetric, $N_f(X,Y)$ is orthogonal to $\xi_i$ for all $i$, and
\[
 g(N^{(1)}(X,Y),Z)=-\frac43\,{\rm d}F(X,Y,fZ)
+2\sum\nolimits_i {\rm d}\eta^i(X,Y)\eta^i(Z);
\]
\item[\rm (iii)] $N^{(5)}$ is totally skew-symmetric and
\[
N^{(5)}(X,Y,Z)=-\frac13\,{\rm d}F(X,Y,\widetilde QZ),\qquad \widetilde Q=Q-I;
\]
\item[\rm (iv)] $\nabla^gQ=\nabla Q=0$; hence, $Q$ has constant eigenvalues
and their multiplicities on $M$;
\item[\rm (v)] there exist $k\ge1$ mutually orthogonal even-dimensional distributions $\mathcal D_1,\dots,\mathcal D_k\subset\mathcal D$ such that
$\bigoplus_{j=1}^k\mathcal D_j=\mathcal D$ and $\mathcal D_j$ are eigen-distributions of $Q$ with constant eigenvalues $0<\lambda_1<\dots<\lambda_k$; moreover, the distributions $\mathcal D_j$ are involutive and define $\nabla^g$-totally geodesic foliations, and $M(f,Q,\vec\xi,\vec\eta,g)$ is locally a
$(1,\dots,1,\lambda_1,\dots,\lambda_k)$-product of $\mathbb R^s$ and $k$ nearly K\"ahler manifolds.
\end{enumerate}
\end{theorem}

\begin{proof}
By Theorem~\ref{Pr-2.7}, $\nabla g=0$ and $(\nabla^g_XF)(Y,Z)=\frac13{\rm d}F(X,Y,Z)$,
that is, $g((\nabla^g_Xf)Y,Z)=-\frac13{\rm d}F(X,Y,Z)$, and ${\rm d}F$ is pure with respect to $f$.
Since $f\xi_i=0$ and $\mathcal D=\operatorname{Im}f$,
purity gives ${\rm d}F(\xi_i,\cdot,\cdot)=0$ and $T(\xi_i,\cdot,\cdot)=0$ for all $i$.

(i) Putting $Y=\xi_i$ above gives $(\nabla^g_Xf)\xi_i=0$, i.e.\ $f\nabla^g_X\xi_i=0$; hence $\nabla^g_X\xi_i\in\ker f$ for all $X$ and $i$, so $\ker f$ is $\nabla^g$-parallel, and therefore so is $\mathcal D=(\ker f)^\perp$. Both distributions are involutive, and the local splitting, with flat $\mathbb R^s$-factor tangent to $\ker f$, follows from the de Rham decomposition theorem \cite{KN}; a parallel
orthonormal frame of $\ker f$ exists locally. For $s=1$,
$\nabla^g_X\xi\in\ker f$ and $\nabla^g_X\xi\perp\xi$ give
$\nabla^g\xi=0$ as in Theorem~\ref{T-3.18}(i); for $s>1$ the given frame $\{\xi_i\}$ may rotate inside $\ker f$ (see Remark~\ref{Rem-8.7}), so $\nabla^g\xi_i=0$ needs an extra assumption. If ${\rm d}\eta^i=0$, then
$g(\nabla^g_X\xi_i,\xi_j)={\rm d}\eta^i(X,\xi_j)
+g(\nabla^g_{\xi_j}\xi_i,X)=0$ by Proposition~\ref{prop:f-geodesic}, hence $\nabla^g\xi_i=0$.

(ii) The formula for $N_f$ is Theorem~\ref{Pr-2.7}(ii), and
$N_f(X,Y)\perp\xi_i$ since $dF(X,Y,f\xi_i)=0$; the formula for $N^{(1)}$ follows from its definition.

For (iii) and (iv) note the identity, for $\omega={\rm d}F$ (the purity of ${\rm d}F$) or $\omega=T$,
\[
\omega(\widetilde QX,Y,Z)=\omega(X,\widetilde QY,Z)
=\omega(X,Y,\widetilde QZ),
\]
which follows from $\widetilde Q=-f^2-I+\sum_i\eta^i\otimes\xi_i$,
$\omega(\xi_i,\cdot,\cdot)=0$ and purity of $\omega$:
$\omega(f^2X,Y,Z)=\omega(fX,fY,Z)=\omega(X,f^2Y,Z)$, etc. Hence, $S(X,Y,Z)={\rm d}F(X,Y,\widetilde QZ)$ is totally skew-symmet\-ric.

(iii) The ${\rm d}\eta^i$-terms in \eqref{eq:f-nabla-f} vanish under (i): indeed, we have ${\rm d}\eta^i(fU,V)=g(\nabla^g_{fU}\xi_i,V)$ since $\nabla^g_V\xi_i\in\ker f\perp fU$, and
$g(\nabla^g_U\xi_i,\xi_j)$ is skew in $i,j$; checking the cases $X,Y,Z\in\mathcal D$ or $\ker f$ by multilinearity, each group of ${\rm d}\eta^i$-terms is either zero or cancels in pairs. Inserting this,
\begin{align*}
 g\big((\nabla^g_Xf)Y,Z\big)&=-\frac13\,{\rm d}F(X,Y,Z),\\
 {\rm d}F(X,fY,fZ)&={\rm d}F(X,Y,f^2Z)=-{\rm d}F(X,Y,\widetilde QZ)
\end{align*}
(using ${\rm d}F(X,Y,\xi_i)=0$) and, by (ii),
$g(N^{(1)}(Y,Z),fX){=}-\frac43{\rm d}F(Y,Z,f^2X)=\frac43{\rm d}F(X,Y,\widetilde QZ)$ into \eqref{eq:f-nabla-f}. This gives
\[
-\frac23{\rm d}F(X,Y,Z)
=-{\rm d}F(X,Y,Z)+\frac13{\rm d}F(X,Y,\widetilde QZ)+N^{(5)}(X,Y,Z),
\]
hence $N^{(5)}(X,Y,Z)=-\frac13{\rm d}F(X,Y,\widetilde QZ)$, totally skew-symmetric by the remark above. Note that the right-hand side is independent of $\alpha$ and vanishes for $Q=I$.

(iv) From $Q=-f^2+\sum_i\eta^i\otimes\xi_i$,
\begin{align*}
 g\big((\nabla^g_XQ)Y,Z\big) = \frac13\big[{\rm d}F(X,fY,Z)-{\rm d}F(X,Y,fZ)\big]
 +\sum\nolimits_i\big[g(\nabla^g_X\xi_i,Y)\eta^i(Z) +\eta^i(Y)g(\nabla^g_X\xi_i,Z)\big].
\end{align*}
The bracket vanishes by purity of ${\rm d}F$, and the sum vanishes by (i): for $Y,Z\in\mathcal D$ both terms are zero since $\nabla^g_X\xi_i\in\ker f\perp\mathcal D$, and for
$Y=\xi_j$, $Z=\xi_\ell$ it equals
$g(\nabla^g_X\xi_\ell,\xi_j)+g(\nabla^g_X\xi_j,\xi_\ell)=0$ by skew-symmetry in the indices. Hence $\nabla^gQ=0$. Moreover, $\nabla_XY=\nabla^g_XY+\frac12T(X,Y)$ by
Theorem~\ref{Pr-2.7},~so
\[
g\big((\nabla_XQ)Y,Z\big)
=\frac12\big[T(X,QY,Z)-T(X,Y,QZ)\big]=0
\]
by the identity above applied to $\omega=T$ (note
$T(X,\xi_i,\cdot)=0$). Thus $\nabla^gQ=\nabla Q=0$.

(v) By (iv), $Q|_{\mathcal D}$ has $k\ge1$ distinct eigenvalues $\lambda_j>0$ of even multiplicities $n_j$, $\sum_jn_j=2n$. By~Lemma~\ref{L-2.4} with $s$ as above and $\nu_i=1$ on
$\ker f=\operatorname{span}\{\xi_1,\dots,\xi_s\}$ (since $Q\xi_i=\xi_i$), there is an $f$-$Q$-basis of $T_xM$ in which $f$ and $Q$ restricted to $\mathcal D_x$ have block-diagonal forms
$f|_{\mathcal D}=[\sqrt{\lambda_1}J_{n_1},\dots,\sqrt{\lambda_k}J_{n_k}]$
and $Q|_{\mathcal D}=[\lambda_1I_{n_1},\dots,\lambda_kI_{n_k}]$, where
$J_{n_j}$ is a complex structure on an $n_j$-dimensional subspace of $\mathcal D_x$. Since $Q$ is $\nabla^g$-parallel, we get the same structure at each point of $M$, i.e.\ $k$ and all $\lambda_j$ are constant on $M$, and there exist mutually orthogonal $\nabla^g$-parallel (and $f$-invariant) eigen-distributions
$\mathcal D_j\subset\mathcal D$ of $Q$ with constant distinct eigenvalues $\lambda_j$. The rest of the proof is similar to the proof of Theorem~\ref{Th-001}, using (i) for the $\mathbb R^s$-factor.
\end{proof}

\begin{corollary}[Einstein connection, $\alpha=2$]
Let $M(f,Q,\vec\xi,\vec\eta,g)$ be a connected weak metric $f$-manifold and $\nabla$ the Einstein connection of the nonsymmetric Riemannian manifold $(M,G=g+F)$, i.e.\ the weighted Einstein connection with $\alpha=2$, with totally skew-symmetric torsion $T$ satisfying the purity condition \eqref{E-f-torsion}. Then $\nabla g=0$,
\[
T=-\nabla^gF\ \ \text{as $(0,3)$-tensors},\ \
(\nabla^g_Xf)Y=T(X,Y)\ \text{as vector-valued tensors},
\]
$\nabla^g_X\xi_i\in\ker f$, $Q$ is $\nabla^g$- and $\nabla$-parallel with constant eigenvalues,
\[
 N^{(5)}(X,Y,Z)=-\frac13\,{\rm d}F(X,Y,\widetilde QZ),
\]
and $M$ is locally a $(1,\dots,1,\lambda_1,\dots,\lambda_k)$-product of $\mathbb R^s$ and $k$ nearly K\"ahler manifolds, as in Theorem~{\rm \ref{thm:weak-f}(v)}.
Conversely, every such product carries a unique Einstein connection with pure totally skew-symmetric torsion, namely
$\nabla=\nabla^g+\frac12\,T$ with $T$ as in
Example~{\rm\ref{ex:product-f}} at $\alpha=2$,
$T_j=-\frac{\sqrt{\lambda_j}}3\,{\rm d}F_j$ on the $j$-th factor and
$T(\xi_i,\cdot,\cdot)=0$.
\end{corollary}

\begin{proof}
This is Theorem~\ref{thm:weak-f} at $\alpha=2$, where
$P=2I$ and $T(X,Y,PZ)=-\frac23\,{\rm d}F(X,Y,Z)$ gives
$T=-\frac13\,{\rm d}F=-\nabla^gF$ by Theorem~\ref{Pr-2.7}; the converse is Example~\ref{ex:product-f} at $\alpha=2$.
\end{proof}

\begin{remark}\label{Rem-8.7}\rm
The frame $\{\xi_i\}$ in Theorem~\ref{thm:weak-f} is not canonical for $s>1$: rotating it by a point-dependent orthogonal transformation preserves $f$, $Q$, $g$ and all hypotheses, but destroys $\nabla^g\xi_i=0$ and ${\rm d}\eta^i=0$ in general. Thus (i) is sharp as stated: the parallel object is the distribution $\ker f$, not the individual $\xi_i$. This is the new phenomenon for $p=s>1$ compared with Section~\ref{sec:w.a.c.m}; the brackets $[\xi_i,\xi_j]$ lie in $\ker f$ and vanish for a parallel frame.
\end{remark}

\begin{corollary}
Under the assumptions of Theorem~\ref{thm:weak-f}, $M$ is weak almost $C$ if and only if ${\rm d}F=0$ and ${\rm d}\eta^i=0$ for all $i$, in which case $\nabla^g\xi_i=0$, the nearly K\"ahler factors in {\rm (v)} are K\"ahler, and $T=0$, $\nabla=\nabla^g$; $M$ cannot be weak almost $\mathcal S$ for $n\ge1$. In particular, a weak $\mathcal S$-manifold admitting a weighted Einstein connection with pure totally skew-symmetric torsion does not exist, while a weak $C$-manifold admitting one is locally a product of $\mathbb R^s$ and K\"ahler manifolds with $Q$ parallel. For $\alpha=2$ this says: the Einstein connection with pure totally skew-symmetric torsion on a weak $\mathcal S$-manifold does not exist, and on a weak $\cal C$-manifold it
coincides with $\nabla^g$.
\end{corollary}

\begin{proof}
Weak almost $C$ means ${\rm d}F=0$ and ${\rm d}\eta^i=0$; by
Theorem~\ref{thm:weak-f}(i) the latter gives $\nabla^g\xi_i=0$.
Conversely, if ${\rm d}F=0$ and ${\rm d}\eta^i=0$ then $M$ is weak almost $C$ by definition. Hence, under the assumptions, weak almost $C$ is equivalent to ${\rm d}F=0$ and ${\rm d}\eta^i=0$; then $\nabla^gF=\frac13\,{\rm d}F=0$, so each factor in (v), with complex structure
$\lambda_j^{-1/2}f|_{\mathcal D_j}$, is K\"ahler, and
$T(X,Y,PZ)=-\frac23\,{\rm d}F(X,Y,Z)=0$ with $P$ invertible gives $T=0$. Weak almost $\mathcal S$ gives $F={\rm d}\eta^i$; but for $X,Y\in\mathcal D$,
${\rm d}\eta^i(X,Y)=g(\nabla^g_X\xi_i,Y){-}g(\nabla^g_Y\xi_i,X){=}0$ by Theorem~\ref{thm:weak-f}(i), contradicting the non-degeneracy of $F|_{\mathcal D}$ for $n\ge1$.
\end{proof}

\begin{example}\label{ex:product-f}
\rm
Let $(M_j,f_j,g_j)$, $1\le j\le k$, and $\lambda_j>0$ be as in Example~\ref{ex:product-nk}, and let $M=\mathbb R^s\times\prod_{j=1}^kM_j$ with
\begin{align*}
g&=\sum_i dt_i^2\oplus\bigoplus\nolimits_{j=1}^k g_j,\ \
\xi_i=\partial_{t_i},\quad \eta^i=dt_i,\ \
f=0\oplus\bigoplus\nolimits_{j=1}^k\sqrt{\lambda_j}f_j,\\
Q&=-f^2+\sum\nolimits_i\eta^i\otimes\xi_i
=I_s\oplus\bigoplus\nolimits_{j=1}^k\lambda_jI_j .
\end{align*}
Then $(f,Q,\vec\xi,\vec\eta,g)$ is a weak metric $f$-structure, the
$(1,\dots,1,\lambda_1,\dots,\lambda_k)$-product of $\mathbb R^s$ and $k$ nearly K\"ahler manifolds; ${\rm d}\eta^i=0$, $\nabla^g\xi_i=0$, $\nabla^gQ=0$, $(\nabla^g_Xf)X=0$, and ${\rm d}F$ is pure with respect to $f$ and vanishes whenever one of its arguments is in $\ker f$.
Fix $\alpha\ne0$, put $P=\alpha I+(\alpha-2)f$, and define $T$ by $T=\bigoplus_jT_j$ on $\mathcal D=\bigoplus_jTM_j$, with $T_j$ as in \eqref{ex:T-def}, and $T(\xi_i,\cdot,\cdot)=0$. Since $P\xi_i=\alpha\,\xi_i$
and ${\rm d}F(\xi_i,\cdot,\cdot)=0$, the identity
$T(X,Y,PZ)=-\frac23\,{\rm d}F(X,Y,Z)$ holds for all $X,Y,Z\in TM$, including the $\ker f$-directions.
As in Example~\ref{ex:product-nk}, $T$ is totally skew-symmetric
and pure with respect to $f$ (using $f\xi_i=0$ and
$T(\xi_i,\cdot,\cdot)=0$), and $\nabla=\nabla^g+\frac12T$ satisfies $\nabla g=0$, $\nabla\xi_i=0$ and
\[
(\nabla_XF)(Y,Z)=\frac13\,{\rm d}F(X,Y,Z)-T(X,Y,fZ)
=-\frac\alpha2\,G(T(X,Y),Z),
\]
so $\nabla$ is a weighted Einstein connection with weight $\alpha$, totally skew-symmetric torsion satisfying \eqref{E-f-torsion}. Moreover, $\nabla Q=0$: indeed $\nabla^gQ=0$ and $T(X,\cdot)$ commutes with $Q$, since $T$ preserves each factor $TM_j$ and annihilates $\ker f$, while
$Q$ is a constant multiple of the identity on each of these subspaces. By Theorem~\ref{Pr-2.7}(i),
$(\nabla^g_Xf)Y=\frac\alpha2\,T(X,Y)
+\frac{\alpha-2}{2}\,T(X,fY)$; for $\alpha=2$,
$T(X,Y)=(\nabla^g_Xf)Y$ and $T=-\nabla^gF$ as
(0,3)-tensors. Uniqueness among weighted Einstein connections with totally skew-symmetric torsion satisfying \eqref{E-f-torsion} follows from Theorem~\ref{Pr-2.7} as in Example~\ref{ex:product-nk}, $P$ being invertible. As there, $\nabla$ is not the direct sum of the factor Einstein connections unless $\lambda_j=1$ for all $j$; on mixed pairs and in the $\ker f$-directions, $\nabla=\nabla^g$. Thus the decompositions in Theorem~\ref{thm:weak-f}(v) occur for every $\alpha\ne0$, every $s\ge1$ and every choice of distinct $\lambda_j>0$.
\end{example}

\section{Conclusion}

The weighted Einstein condition with a weight $\alpha\ne0$ unifies several classes of connections with torsion on nonsymmetric Riemannian manifolds, including the Einstein connection of nonsymmetric gravitational theory ($\alpha=2$). The key algebraic point is that, for totally skew-symmetric torsion, purity of $T$ with respect to $f$ is equivalent to the preservation of $g$; the torsion is then expressed through ${\rm d}F$ for every $\alpha\ne0$, and the familiar identity $T=-\nabla^gF$ is recovered at $\alpha=2$.  In the Codazzi case, the condition
$\nabla g=0$ is equivalent to $S(X,Y,Z)=T(X,Y,Z+fZ)$ being a $3$-form, and for $f^2=-I$ purity of $T$ follows automatically. These facts yield the weak nearly K\"ahler property and the local de Rham splitting of weak almost Hermitian, weak almost contact metric manifolds and weak metric $f$-manifolds admitting a weighted Einstein connection with pure torsion, extending the corresponding results for $\alpha=2$ and for the classical structures with $Q=I$.
Section~\ref{sec:weak-f} extends the results of Sections~\ref{sec:03} and \ref{sec:w.a.c.m} to weak
metric $f$-manifolds with $s\ge1$ characteristic vector fields, including weak almost $\cal S$- and weak almost $\cal C$-manifolds: the same rigidity holds, with local splitting off an $\mathbb R^s$-factor and a decomposition of the contact distribution into nearly K\"ahler factors according to the spectrum of $Q$, and such decompositions occur for every $\alpha \ne 0$ (Example~\ref{ex:product-f}). Further questions include the para-$f$-contact and indefinite cases, global splitting under completeness, and the curvature and field equations of weighted NGT~spaces.

\end{document}